\documentclass[submission]{dmtcs-episciences}
\usepackage[UKenglish]{babel}
\let\qed\relax
\usepackage{amsmath}
\usepackage{amssymb}
\usepackage{amsthm}        
\usepackage{mathabx}
\usepackage{xspace}
\usepackage{complexity}
\usepackage[authoryear,round]{natbib}
\usepackage[appendix=append]{apxproof}
\usepackage{url}
\usepackage{cleveref}
\usepackage{booktabs}
\usepackage{multirow}
\usepackage{shuffle}
\DeclareFontFamily{U}{shuffle}{}
\DeclareFontShape{U}{shuffle}{m}{n}{ <-8>shuffle7 <8->shuffle10}{}
\usepackage{forest}
\usepackage{tikz}
\usetikzlibrary{shapes.geometric}
\usetikzlibrary{positioning}
\usetikzlibrary {arrows.meta}
\usetikzlibrary {bending}
\usetikzlibrary{shadows}
\usetikzlibrary{shadows.blur}
\usetikzlibrary{calc}
\usetikzlibrary{decorations.pathreplacing}
\usepackage{siunitx}
\usepackage{comment}
\newtheoremrep{theorem}{Theorem}[section]
\newtheoremrep{lemma}[theorem]{Lemma}
\newtheoremrep{proposition}[theorem]{Proposition}
\newtheoremrep{corollary}[theorem]{Corollary}
\theoremstyle{definition}
\newtheorem{example}[theorem]{Example}

\theoremstyle{plain}
\newenvironment{introtheorem}[1]
  {\par\medskip\noindent
   \textbf{Theorem~\ref{#1}.}\ \itshape}
  {\par\medskip}

\newenvironment{introproposition}[1]
  {\par\medskip\noindent
   \textbf{Proposition~\ref{#1}.}\ \itshape}
  {\par\medskip}

\newenvironment{introlemma}[1]
  {\par\medskip\noindent
   \textbf{Lemma~\ref{#1}.}\ \itshape}
  {\par\medskip}

\newenvironment{introcorollary}[1]
  {\par\medskip\noindent
   \textbf{Corollary~\ref{#1}.}\ \itshape}
  {\par\medskip}
  
\DeclareMathOperator{\SymGroup}{S}

\DeclareMathOperator{\INCREASING}{\imath}
\DeclareMathOperator{\DECREASING}{\Tilde{\imath}}

\DeclareMathOperator{\REV}{r}
\DeclareMathOperator{\COMP}{c}
\DeclareMathOperator{\REVCOMP}{rc}

\DeclareMathOperator{\STANDARD}{std}

\DeclareMathOperator{\Av}{Av}

\usepackage[color=green!30]{todonotes}

\newcommand{\solvedinline}[1]{\todo[inline,color=blue!20]{#1}}
\newcommand{\editM}[1]{\textcolor{black}{#1}}
\newcommand{\editG}[1]{\textcolor{black}{#1}}

\graphicspath{{./figures/}}

\title[Equitable Increasing Decompositions of Permutations]{Equitable Increasing Decompositions of Permutations}
\author[M. Bouvel, G. Fertin and S. Vialette]{%
Mathilde Bouvel\affiliationmark{1}\thanks{\texttt{mathilde.bouvel@loria.fr}}\and
Guillaume Fertin\affiliationmark{2}\thanks{\texttt{guillaume.fertin@univ-nantes.fr}}\and
Stéphane Vialette\affiliationmark{3}\thanks{\texttt{stephane.vialette@univ-eiffel.fr}}}
\affiliation{%
Université de Lorraine, CNRS, Inria, LORIA, F-54000 Nancy, France\\
Nantes Université, École Centrale Nantes, CNRS, LS2N, UMR 6004, F-44000 Nantes, France\\
Université Gustave Eiffel, CNRS, LIGM, F-77454 Marne-la-Vallée, France}


\begin{document}

%%%%%%%%%%%%%%%%%%%%%%%%%%%%%%%%%%%%%%%%%%%%%%%%%%%%%%

\maketitle

%%%%%%%%%%%%%%%%%%%%%%%%%%%%%%%%%%%%%%%%%%%%%%%%%%%%%%

\begin{abstract}
We study partitions of permutations into increasing subsequences of equal length. Given a permutation $\pi\in\SymGroup(n)$ and a divisor $k$ of $n$, we ask whether $\pi$ can be partitioned into $k$ increasing subsequences, each of length $m=n/k$, or equivalently, whether $\INCREASING_m = 12\cdots m$ is a \emph{$k$-th shuffle root} of $\pi$. This recognition problem is equivalent to equitable proper vertex coloring of permutation graphs. We investigate various aspects of this problem: its complexity as a function of the number $k$ of subsequences, and of their common length $m$, how this complexity evolves under pattern avoidance, or when the number of subsequences is quantified (universally or existentially) over the nontrivial proper divisors of~$n$.

For prescribed $k$, we obtain an $n^{O(k)}$-time algorithm and establish $\W[1]$-hardness parameterized by $k$, even on $\Av(231)$ and $\Av(312)$. The problem is $\NP$-complete on these classes when $k$ is part of the input, and remains $\NP$-complete on unrestricted permutations for every fixed subsequence length $m\geq6$. 
For $k=2$, we give a feasibility criterion through imbalances of bipartitions, yielding an $O(n^{3/2})$-time algorithm. These bipartitions can equivalently be interpreted on the sum-indecomposable factors of permutations, or on the connected components of the corresponding permutation graph. 
%For $k=2$, we characterize feasibility through the bipartition imbalances of the connected components of the permutation graph, yielding an $O(n^{3/2})$-time algorithm.

Pattern avoidance leads to contrasting complexity
results. Recognition is solvable in linear time
on $\Av(132)$ and $\Av(213)$, and in polynomial
time on $\Av(123)$. On $\Av(321)$, we obtain an
$n^{O(\min\{k,m\})}$-time algorithm, and hence
a $2^{O(\sqrt n\log n)}$-time algorithm when both
parameters vary. Whether recognition is
polynomial-time solvable on this class remains
open.

We also consider the existential and universal increasing-root problems, which ask whether an increasing $k$-root exists for at least one, or for every, nontrivial proper divisor $k$ of $n$. Both problems are $\NP$-complete, and deciding whether no such root exists is $\coNP$-complete. To prove this, we actually show a stronger result: hardness holds even when restricted to permutations of prime-square length, where the existential and universal conditions coincide. Finally, we show that increasing-root feasibility is upward closed under divisibility. This reduces universal recognition to the prime divisors of $n$ and existential recognition to the corresponding maximal proper divisors. As consequences, universal recognition is polynomial-time solvable when the prime factors of $n$ are bounded, and both quantified problems are polynomial-time solvable when $n$ is a power of two.
\end{abstract}

%%%%%%%%%%%%%%%%%%%%%%%%%%%%%%%%%%%%%%%%%%%%%%%%%%%%%%
% Introduction
%%%%%%%%%%%%%%%%%%%%%%%%%%%%%%%%%%%%%%%%%%%%%%%%%%%%%%

\section{Introduction}
\label{section:introduction}

\subsection{The increasing-root problem}
Shuffle operations construct combinatorial objects by interleaving smaller objects while preserving their internal order. For words, they are fundamental in formal language theory and combinatorics on words; see, for example,~\cite{Lothaire1983,BerstelPerrin1985}. A basic recognition problem asks whether a word is a shuffle of two copies of the same word, or a \emph{shuffle square}. \cite{BussSoltys2014} proved that recognizing shuffle squares is $\NP$-complete; see also~\cite{DBLP:journals/tcs/RizziV23}.

For permutations, the analogous operation partitions the entries into subsequences inducing prescribed patterns, an operation also considered in the algebraic framework of permutation patterns by~\cite{Vargas2014}. \cite{GiraudoVialette2018} introduced and studied square permutations, which can be partitioned into two subsequences inducing the same pattern. 
%Further algorithmic aspects of permutation unshuffling were investigated by~\cite{DBLP:conf/tamc/FertinGHV19}. 
More generally, a permutation is a $k$-shuffle if its entries can be partitioned into $k$ subsequences inducing a common pattern, which we call a \emph{$k$-th shuffle root}.
For example, the permutation $\pi = 31426587$ is a 2-shuffle, since it can be partitioned into the two subsequences $3657$ and $1428$, both inducing the pattern $1324$, which is therefore a 2nd shuffle root of~$\pi$. 

Recognizing a general shuffle root involves two choices: the common pattern and the partition of the entries into its copies. We isolate the second by requiring the common pattern to be increasing. Its shape is then determined by its length, but the partition must still satisfy two simultaneous constraints: every subsequence must be increasing, and all subsequences must have the same length. The first condition alone is easy to handle; the second introduces a balance requirement that fundamentally changes the computational problem. Understanding this additional constraint is the central motivation of the present work. 

The problem we study can therefore be phrased as follows: Can the elements of $\pi$ (a permutation of size $n$) be partitioned into $k$ sets, each of size $n/k$, and each inducing an increasing subsequence? Here, $\pi$ is always part of the input of the problem. However, the integer $k$ (dividing $n$) may be part of the input or not, and may be universally or existentially quantified, yielding several variants of the problem. 
When the answer to the above question is yes, we say that $\pi$ is a \emph{feasible} instance of the problem, thus allowing ourselves to discuss the \emph{feasibility} of an instance. 

% \medskip
\subsection{\editM{Classical notions of permutation combinatorics and algorithmic complexity}}
%\todo[inline]{MB: le contenu de cette sous-section était déjà présent avant, mais faisait partie du 1.1.. On a décidé de l'isoler dans une nouvelle sous-section ici, pour ensuite le compléter par les def de XP, FPT, W[1]-dur, et peut-être y mentionner les problèmes classiques qu'on utilise dans les réductions (avec leur complexité) $\Rightarrow$ TODO pour Guillaume }

Before presenting our results and their context more precisely, we recall some terminology and notation. 
For a positive integer $n$, let $[n]=\{1,\ldots,n\}$, let $\SymGroup(n)$ denote the set of permutations of $[n]$, and write $\INCREASING_n=12\cdots n$. Given $\pi\in\SymGroup(n)$ and a divisor $k$ of $n$, we say that $\pi$ admits an \emph{increasing $k$-root} if its positions can be partitioned into $k$ sets of size $n/k$, each inducing an increasing subsequence. \editM{(It would be more precise to write an \emph{increasing $k$-shuffle-root}, but we omit the word shuffle for brevity.)} Equivalently,~$\pi$ is a shuffle of $k$ copies of $\INCREASING_{n/k}$. We call $k$ the number of subsequences and $m=n/k$ their common length.

For example, $\pi=345162$ can be partitioned into two increasing subsequences, $3456$ and $12$, but not into two increasing subsequences of length three, hence does not admit an increasing $2$-root. It however admits an increasing $3$-root, witnessed by the subsequences $34$, $56$, and $12$. Thus feasibility depends not only on whether the permutation can be partitioned into increasing subsequences, but also on how their lengths can be balanced.

We use classical notation for permutation patterns and
operations (see, e.g.,~\cite{Bevan2015} or~\cite{Bona2022}). A permutation $\pi$ contains a pattern
$\sigma$ if some subsequence of $\pi$ (then called an \emph{occurrence} of~$\sigma$) has the same
relative order as $\sigma$; otherwise, $\pi$ avoids
$\sigma$. For example, $\pi=24513$ contains the pattern $\sigma=132$, as seen for instance through its occurrence $253$; this permutation $\pi$ however avoids the pattern $321$ (it contains no subsequence of three elements in decreasing order). 

We write $\Av(\sigma_1,\ldots,\sigma_t)$
for the class of permutations avoiding all the
listed patterns. The standardi\-zation
$\STANDARD(w)$ of a sequence of distinct integers
$w$ is the permutation obtained by replacing its
entries with their ranks (i.e., smallest one by $1$, second smallest by $2$, and so on). We say that a subsequence $w$ of a permutation $\pi$ \emph{induces} the pattern $\sigma$ when $\STANDARD(w) =\sigma$. 

\medskip

\editG{In terms of computational complexity classes, 
%we say that 
a \editM{decision} problem of input size $n$ is \editM{is defined to be} in~\XP{} w.r.t some parameter $k$ whenever there exists an algorithm that solves it in time $O(n^{f(k)})$, where $f$ is any computable function. A problem is said to be fixed-parameterized tractable (or FPT) w.r.t. some parameter $k$ whenever there exists an algorithm that solves it in time $O(\operatorname{poly}(n)\cdot g(k))$, where $\operatorname{poly}(n)$ describes any polynomial function in $n$, and $g$ is any computable function. The corresponding complexity class is called \FPT. \editM{In particular, $\FPT \subseteq \XP$ but the converse inclusion does not hold a priori.} \editM{We do not give the full definition of} the complexity class \W[1] \editM{, but just mention} %is a class
that \editM{it} contains all fixed-parameter tractable problems, i.e. $\FPT\subseteq\W[1]$. \editM{A classical} assumption in parameterized complexity theory is that $\FPT\neq \W[1]$. Consequently, if a problem is \W[1]-hard w.r.t. some parameter $k$, it is \editM{believed} %assumed 
that it cannot be solved $O(\operatorname{poly}(n)\cdot g(k))$ time.  
Otherwise stated, intuitively, \W[1]{} is to \FPT{} what \NP{} is to~\P. See also~\cite{DowneyFellows2013,CyganEtAl2015} for more details.}

\editG{Some classical problems will be also defined and discussed in this paper (e.g., \textsc{Bin Packing} and some of its variants, or \textsc{Subset Sum}). We refer to~\cite{GareyJohnson1979} for more information on these problems and their associated computational complexity behaviors.}

\editG{Finally, several graph classes will be discussed in this paper, starting with permutation graphs. We refer to~\cite{brandstadt1999graph} for their full definitions.}

\medskip

\editM{Other notions or problems, classical to some extent, will be introduced along the way. In the rest of this introduction, we take the liberty of using such notions, although they will only be defined later in the article.}

\subsection{\editG{Graph-theoretic interpretation of the increasing-root problem}}
%Graph context for our work}
%\todo[inline]{GF: je ne suis pas fan de ce titre (mais n'ai pas d'autre proposition non plus!)}
\paragraph*{Increasing roots and equitable coloring.}

The balance requirement has an exact graph-theoretic interpretation. The \emph{permutation graph} $G(\pi)$ of a permutation $\pi\in\SymGroup(n)$ has vertex set $[n]$, with vertices $i<j$ adjacent precisely when $\pi_i>\pi_j$. \editM{This characterizes the hereditary family of permutation graphs.} %\todo{GF: ajouter une réf pour ce paragraphe sur les (familles de) graphes? \\
%MB et GF le 20/11 : on choisit Graph classes: a survey (si tout y est) \\
%$\Rightarrow$ TODO pour Guillaume } 
An independent set of $G(\pi)$ is an increasing subsequence of $\pi$, so $\pi$ admits an increasing $k$-root if and only if $G(\pi)$ admits a proper $k$-coloring \editG{of its vertices} whose color classes all have size $n/k$.
% TODO passer à permutation graph partout 

A proper vertex coloring of a graph is said to be \emph{equitable} if the sizes of any two color classes differ by at most one, see~\cite{Meyer1973}. Since $k$ divides $n$, equitability is equivalent to all $k$ classes having exactly $n/k$ vertices. Consequently, recognizing increasing $k$-roots is precisely \textsc{$k$-Equitable Proper Coloring} on permutation graphs, restricted to instances in which $k$ divides the number of vertices. Conversely, a permutation representation of a permutation graph can be constructed in polynomial time, as shown by~\cite{McConnellSpinrad1999}, so the two formulations are algorithmically equivalent.

This equivalence also has a natural scheduling
interpretation. The vertices represent tasks, edges
represent conflicts, and colors represent groups of
tasks that can be processed together. An equitable
coloring assigns conflicting tasks to different groups
while distributing the workload evenly among them.
Increasing-root recognition is therefore a balanced
scheduling problem whose conflict graph is a
permutation graph.

The same correspondence has an order-theoretic interpretation. A permutation defines a partially ordered set in which two positions are comparable when they occur in increasing order both in position and in value. Its chains are the increasing subsequences of the permutation. Increasing-root recognition therefore asks whether this two-dimensional order can be partitioned into chains of equal size, connecting the problem with the classical chain--antichain theory of partially ordered sets (see~\cite{Dilworth1950}) and with equal-size chain-partition problems.

The distinction from ordinary coloring is essential. By the chain--antichain correspondence, the minimum number of increasing subsequences needed to partition a permutation is the length of its longest decreasing subsequence. Equivalently, the chromatic number of its permutation graph is determined by a longest decreasing subsequence. This is consistent with the fact that permutation graphs are perfect (see~\cite{Golumbic2004}). Thus finding an unrestricted partition into increasing subsequences is polynomial-time solvable, while imposing equal class sizes can make recognition computationally hard. The results \editG{presented in Section~\ref{subsec:contributions}} measure the additional complexity introduced by this balance requirement.

\paragraph*{Related work.}

Equitable coloring was introduced by~\cite{Meyer1973}. The classical theorem of~\cite{HajnalSzemeredi1970} guarantees an equitable $k$-coloring of every graph of maximum degree $\Delta$ whenever $k\geq\Delta+1$. The algorithmic complexity of equitable coloring has subsequently been investigated on numerous restricted graph classes. \cite{BodlaenderFomin2005} established polynomial-time solvability on graphs of bounded treewidth, while~\cite{FellowsEtAl2011} proved $\W[1]$-hardness when parameterized by treewidth together with the number of colors. These results illustrate the distinction between polynomial-time solvability for each fixed parameter value and fixed-parameter tractability.

Parameterized hardness results are also known for equitable coloring on restricted graph classes, including block graphs and disjoint unions of split graphs (see~\cite{GomesLimaSantos2019}). These results are particularly relevant to our reductions, which use closely related complete split-graph gadgets. 

A related graph coloring problem is \textsc{Bounded Coloring}, in which each color class is required to have size at most a prescribed integer $m$. This is also naturally interpreted as a scheduling problem with conflicts and bounded capacity. \cite{Jansen2003} proved that bounded coloring is $\NP$-complete on permutation graphs for every fixed $m\geq6$. Although bounded coloring does not require equal class sizes, a suitable addition of isolated vertices converts its instances into equitable-coloring instances. We use this observation to obtain hardness results for increasing roots of fixed subsequence length.

\subsection{Parameters and main contributions}
\label{subsec:contributions}
Two quantities govern the increasing root problem: the number $k$ of subsequences and their common length $m=n/k$. Although linked by $km=n$, they lead to markedly different complexity behavior. Fixing $k$ yields a polynomial-time algorithm, but parameterizing by $k$ does not yield fixed-parameter tractability unless $\FPT=\W[1]$. By contrast, fixing $m$ does not guarantee polynomial-time solvability: the problem is $\NP$-complete for every fixed $m\geq6$.

We investigate how this asymmetry interacts with pattern avoidance and with the arithmetic of the permutation length. Our results concern three related questions: recognizing increasing roots with a prescribed number of subsequences, determining how pattern restrictions affect recognition, and deciding whether increasing roots exist for some or all admissible numbers of subsequences. Throughout, permutations remain our primary objects; the permutation graph correspondence provides both structural tools and interpretations of the complexity results. The rest of this introduction presents an overview of the results we obtain, and the essential elements of their proofs. 

\paragraph*{Increasing $2$-roots.}

We first consider $k=2$. A permutation of even length admits an increasing $2$-root precisely 
when it is a shuffle of two increasing subsequences of the same size. 
Equivalent, this happens when its permutation graph is bipartite and has a bipartition into equally sized classes. Being a shuffle of two increasing subsequences (or, in other words, bipartiteness of the corresponding permutation graph) is equivalent to the avoidance of $321$. It remains the essential difficulty of balancing the two sides of the bipartition.

For $\pi$ a permutation avoiding $321$, let $C_1,\ldots,C_r$ be the sum-indecomposable factors of $\pi$, and fix a bipartition $(A_i,B_i)$ of each factor into two increasing subsequences. This bipartition is unique up to exchanging its sides (by sum-indecomposability of each factor). 
In terms of graphs, each $C_i$ corresponds to a connected component of $G(\pi)$, and $(A_i,B_i)$ to its two color-classes. 
Hence the question of balancing the sizes of the two increasing subsequences amounts to choosing an orientation ($(A_i,B_i)$ or $(B_i,A_i)$) for each factor (or component) so that the total difference between the two color-class sizes vanishes. 
\editM{Here and throughout the article, we use the notation $|S|$ to denote the cardinality of any finite set $S$.}

\begin{introproposition}{prop:component-balancing}
Let $\pi\in\SymGroup(2m)$, and let $C_1,\ldots,C_r$ be the sum-indecomposable factors of $\pi$. Then $\pi$ admits an increasing $2$-root if and only if $\pi$ avoids $321$ and, for one and hence %\todo{GF: je ne connais pas cette expression. J'aurais bien dit "for every choice"... \\ MB: "for one (equivalently, for every)" ?} 
every choice of bipartitions
$(A_i,B_i)$ of its factor into two increasing subsequences, there exist signs $\varepsilon_1,\ldots,\varepsilon_r\in\{-1,+1\}$ such that $\sum_{i=1}^r\varepsilon_i(|A_i|-|B_i|)=0$.
\end{introproposition}
%\begin{introproposition}{prop:component-balancing}
%Let $\pi\in\SymGroup(2m)$, and let $C_1,\ldots,C_r$ be the connected components of $G(\pi)$. Then $\pi$ admits an increasing $2$-root if and only if $G(\pi)$ is bipartite and, for one and hence every choice of bipartitions
%$(A_i,B_i)$ of its components, there exist signs $\varepsilon_1,\ldots,\varepsilon_r\in\{-1,+1\}$ such that $\sum_{i=1}^r\varepsilon_i(|A_i|-|B_i|)=0$.
%\end{introproposition}

This reduces recognition (when $k=2$) to a \textsc{Subset Sum} instance whose total weight is bounded by the permutation length. Exploiting the number of distinct positive component imbalances gives the following bound.

\begin{introcorollary}{cor:increasing-2-root-algorithm}
Given a permutation $\pi\in\SymGroup(n)$, one can decide in $O(n^{3/2})$ time whether $\pi$ admits an increasing $2$-root.
\end{introcorollary}

We also specialize the component-balancing criterion to subclasses of $\Av(321)$ whose permutation graph components have particularly simple structures, including edges, stars, and complete bipartite graphs. These results establish a tractable starting point for the more general recognition problem.

\paragraph*{Prescribed roots and the two parameters.}

For fixed but arbitrary $k$, the increasing root problem can be solved by a dynamic program scanning the permutation while recording the lengths and last values of the partial increasing subsequences. This gives an \XP\ algorithm parameterized by the number of subsequences. (We recall that a decision problem parameterized by $k$ belongs to \XP\ when it can be solved by an algorithm whose time complexity is $O(n^{f(k)})$ for a computable function $f$.)

\begin{introproposition}{prop:dp-id-root}
The increasing $k$-root problem can be solved in time $n^{O(k)}$ on permutations of length~$n$. Consequently, parameterized by $k$, the problem belongs to $\XP$.
\end{introproposition}
Thus recognition is polynomial-time solvable for every fixed $k$. We next show that the dependence on~$k$ in the exponent cannot, however, be replaced by an arbitrary computable function of $k$ multiplying a fixed polynomial, unless $\FPT=\W[1]$.
%\todo{GF: bizarre en terme de chronologie: on parle du Thm3.8 avant la Prop3.4\\
%Idée: donner le Thm 3.3 ici. Et parler du Thm 3.8 plus bas dans la partie "pattern avoidance"}

\begin{introtheorem}{theorem:w1-hardness-general}
\editG{The increasing $k$-root problem is $\W[1]$-hard
when parameterized by $k$ and $\NP$-complete
when $k$ is part of the input.}
\end{introtheorem}

The reduction uses complete split-graph gadgets closely related to those occurring in earlier equitable-coloring hardness constructions by~\cite{GomesLimaSantos2019}. Thus, the general \XP\ algorithm is accompanied by a parameterized hardness result\editM{, which in addition holds in a restricted context, as we shall see below with Theorem~\ref{theorem:w1-hardness-312}}.

\medskip

The complementary parameter, the common subsequence length $m=n/k$, behaves differently. Using the bounded-coloring result of~\cite{Jansen2003} 
and a padding argument, we obtain hardness even when $m$ is fixed.

\begin{introproposition}{prop:fixed-factor-length-hardness}
For every fixed integer $m\geq6$, deciding whether a permutation of length divisible by $m$ admits an increasing root with subsequence length $m$ is $\NP$-complete.
\end{introproposition}

The contrast is sharp: fixing the number of subsequences gives polynomial time, whereas fixing their common length can leave an $\NP$-complete problem. This asymmetry will reappear when we allow the number of subsequences to vary.

\paragraph*{Pattern avoidance and permutation-graph structure.}

Pattern avoidance provides a natural first structural
stratification of permutations: forbidding a pattern
of length three imposes a simple local restriction
while corresponding to familiar classes of permutation
graphs. We therefore investigate the six permutation
classes obtained by avoiding a single pattern of
length three. 
Symmetries preserving permutation graphs, notably taking functional inverse and reverse-complementation, group these six patterns into four cases. Observe also that reversal complements the permutation graph, thus pairing the resulting graph classes. 

These avoidance classes also have natural graph-theoretic interpretations. The permutation graphs associated with $\Av(231)$ and $\Av(312)$ are precisely the trivially perfect graphs, while those associated with $\Av(132)$ and $\Av(213)$ are their complements, the co-trivially perfect graphs. Similarly, $\Av(321)$ corresponds to bipartite permutation graphs and $\Av(123)$ to their complements.

Here each graph class is the family of permutation graphs represented by permutations in the corresponding avoidance classes. These correspondences concern the represented graph families, not necessarily all permutation representations of a given graph. In particular, the permutations whose permutation graphs are trivially perfect form a larger class than $\Av(231)$ or $\Av(312)$ individually.

\editG{We first show that the problem remains as hard as stated by Theorem~\ref{theorem:w1-hardness-general}, even when restricted to permutations in $\Av(312)$.}
\begin{introtheorem}{theorem:w1-hardness-312}
\editG{The increasing $k$-root problem is $\W[1]$-hard when parameterized by $k$, even when restricted to $\Av(312)$. It is also $\NP$-complete on this class when $k$ is part of the input.}
\end{introtheorem}

\editM{Theorem~\ref{theorem:w1-hardness-312} simply follows from the proof of Theorem~\ref{theorem:w1-hardness-general}, by observing that the permutation constructed there avoids $312$.}
The above hardness result thus settles the prescribed-root
problem on $\Av(312)$\editM{, and also on $\Av(231)$ simply by taking reverse-complementation (or functional inverse) on permutations}. At the opposite
end of the classification, the recursive structure
of $132$-avoiding permutations yields a linear-time
algorithm, and reverse-complementation transfers
the result to $\Av(213)$.

\begin{introtheorem}{theorem:132-213-polytime}
The increasing $k$-root problem can be solved
in $O(n)$ time on $\Av(132)$ and $\Av(213)$.
\end{introtheorem}

The class $\Av(123)$ is also tractable. Every increasing subsequence has length at most two, so nontrivial recognition reduces to finding a perfect matching among increasing pairs.

The remaining class is $\Av(321)$, whose permutation graphs are precisely the bipartite permutation graphs. Here the bipartite structure yields a subexponential algorithm. Its key ingredient is a bound, valid for arbitrary bipartite graphs, on the number of color classes that must contain vertices from both sides of a bipartition (which we refer to as \emph{mixed}). This bound follows from a combinatorial balancing argument and allows the algorithm to concentrate on a small number of mixed classes.

\begin{introtheorem}{thm:321-subexponential}
Let $\pi\in\Av(321)$ have length $n=km$. Whether $\pi$ admits an increasing $k$-root can be decided in time $n^{O(\min\{k,m\})}$. In particular, the problem can be solved in time $2^{O(\sqrt n\log n)}$.
\end{introtheorem}

Consequently, recognition is polynomial-time solvable on $\Av(321)$ whenever either $k$ or $m$ is fixed, even if the other parameter varies. The complexity when both parameters vary remains open. Equivalently, determining whether equitable proper coloring is polynomial-time solvable on bipartite permutation graphs is an outstanding question arising from our classification.

The four families of graphs arising above exhibit a notable contrast. Equitable coloring is hard on trivially perfect graphs but polynomial-time solvable on their complements. For bipartite permutation graphs we obtain a subexponential algorithm, while the corresponding co-bipartite permutation graphs admit a matching-based polynomial-time algorithm. Thus pattern avoidance affects the complexity of the balance constraint in ways that ordinary coloring alone does not explain.

\begin{table}[ht]
\centering
\small
\setlength{\tabcolsep}{4pt}
\renewcommand{\arraystretch}{1.15}
\begin{tabular}{@{}llll@{}}
\hline
Permutation class
& Fixed $k$
& Fixed $m$
& Variable $k,m$ \\
\hline
$\Av(231),\Av(312)$
& Polynomial
& Not established
& $\NP$-complete; $\W[1]$-hard in $k$ \\

$\Av(132),\Av(213)$
& Polynomial
& Polynomial
& Polynomial \\

$\Av(321)$
& Polynomial
& Polynomial
& $2^{O(\sqrt n\log n)}$; P status open \\

$\Av(123)$
& Polynomial
& Polynomial
& Polynomial \\

Unrestricted
& Polynomial
& Polynomial for $m\leq 2$
& $\NP$-complete; $\W[1]$-hard in $k$ \\
& & Open for $m\in\{3,4,5\}$ & \\
& & $\NP$-complete for $m\geq 6$ & \\
\hline
\end{tabular}
\caption{
Complexity of recognizing increasing $k$-roots,
where $n=km$. The ``Fixed $k$" and ``Fixed $m$" columns indicate
polynomial-time solvability for each fixed value
of the corresponding parameter. The `Fixed $m$"
hardness result for unrestricted permutations
holds for every fixed $m\geq6$.
}
\label{tab:increasing-root-complexity}
\end{table}

Table~\ref{tab:increasing-root-complexity} summarizes the resulting complexity landscape. The contrast is particularly sharp between $\Av(231)$ and $\Av(312)$ on the one hand, where recognition is $\NP$-complete and $\W[1]$-hard when parameterized by $k$, and $\Av(132)$ and $\Av(213)$ on the other hand, where it is polynomial-time solvable. The class $\Av(321)$ occupies an intermediate position: fixing either parameter gives a polynomial-time algorithm, and the general case admits a subexponential algorithm, but its polynomial-time complexity remains unresolved.

\paragraph*{Existential and universal increasing roots.}

So far, the number of subsequences has been prescribed. We now allow it to vary, excluding the trivial values $k=1$ and $k=n$. For a permutation $\pi\in\SymGroup(n)$, the \emph{existential increasing-root problem} asks whether $\pi$ admits an increasing $k$-root for \emph{at least one} nontrivial proper divisor $k$ of $n$. The \emph{universal increasing-root problem} asks whether it admits an increasing $k$-root for \emph{every} such divisor.

These questions measure two different forms of shuffle decomposability: whether some nontrivial balanced decomposition exists, and whether the permutation admits every balanced decomposition permitted by the arithmetic of its length. For prime lengths, there are no nontrivial proper divisors, so the existential condition is false and the universal condition holds vacuously. For composite lengths, the universal condition implies the existential one.

Although the universal problem quantifies over several possible decompositions, it belongs to $\NP$: there are polynomially many divisors, and a decomposition for each can be supplied in a single polynomial-size certificate. Both problems are nevertheless computationally hard.

\begin{introtheorem}{theorem:existential-universal-hardness}
The existential and universal increasing-root problems are both $\NP$-complete. Moreover, deciding whether a permutation admits no increasing $k$-root for any nontrivial proper divisor $k$ of its length is $\coNP$-complete.
\end{introtheorem}

The main obstacle is that a hardness reduction for a prescribed number of subsequences does not exclude increasing roots with other numbers of subsequences. We overcome this by proving hardness even when restricted to permutations of length $p^2$, where $p$ is prime. Such a length has exactly one nontrivial proper divisor, namely $p$, so the existential and universal conditions coincide.

\begin{introtheorem}{theorem:prime-square-hardness}
It is $\NP$-complete to decide, given a permutation $\pi\in\SymGroup(p^2)$, where $p$ is prime, whether $\pi$ admits an increasing $p$-root.
\end{introtheorem}

The reduction starts from exact-fill \textsc{Unary Bin Packing}. It uses the same basic gadget as the prescribed-root hardness reduction, together with polynomial padding that makes the number of subsequences and their common length equal to a prime $p$. The resulting permutation has length $p^2$. This establishes hardness even when the two parameters are balanced, with $k=m=\sqrt n$.

\paragraph*{Simultaneous roots and divisor arithmetic.}

The quantified problems lead naturally to a structural question: how are increasing-root conditions associated with different divisors related? Their principal dependence is a refinement property: if an increasing decomposition has $k$ subsequences and $k$ divides another divisor $\ell$ of the permutation length, each subsequence can be split into $\ell/k$ equal increasing subsequences.

\begin{introlemma}{lemma:refinement-identity-root}
Let $\pi\in\SymGroup(n)$, and let $k,\ell$ be divisors of $n$ with $k\mid\ell$. If $\pi$ admits an increasing $k$-root, then it admits an increasing $\ell$-root.
\end{introlemma}

Thus the set of admissible nontrivial numbers of subsequences is upward closed in the divisor lattice. The minimal and maximal elements of this lattice provide a useful characterization of the two quantified problems.

\begin{introproposition}{prop:extremal-divisors}
Let $\pi\in\SymGroup(n)$, where $n$ is composite.
\begin{enumerate}
\item The permutation $\pi$ admits an increasing $k$-root for every nontrivial proper divisor $k$ of $n$ if and only if it admits an increasing $p$-root for every prime divisor $p$ of $n$.
\item The permutation $\pi$ admits an increasing $k$-root for at least one nontrivial proper divisor $k$ of $n$ if and only if it admits an increasing $(n/p)$-root for at least one prime divisor $p$ of $n$.
\end{enumerate}
\end{introproposition}

The two conditions are governed by opposite ends of the divisor lattice, leading to different algorithmic consequences. Universal feasibility reduces to testing prime numbers of subsequences, whereas existential feasibility reduces to testing prime subsequence lengths. The former allows us to exploit the general \XP\ algorithm parameterized by $k$~; the latter connects the existential problem to the complexity of recognition with fixed subsequence length.

In particular, the \XP\ algorithm for prescribed $k$ gives an $n^{O(P^+(n))}$ algorithm for the universal problem, where $P^+(n)$ is the largest prime factor of $n$. Thus universal feasibility is polynomial-time decidable whenever the prime factors of the permutation length are bounded by a fixed constant.

For the existential problem, the extremal-divisor criterion gives a complementary consequence. If increasing-root recognition is polynomial-time solvable for each subsequence length in a fixed finite set~$S$ of primes, then existential recognition is polynomial-time solvable on permutations whose lengths have no prime divisors outside $S$. Indeed, it suffices to test the subsequence lengths corresponding to the prime divisors of $n$.

For prime-power lengths, the divisor lattice is a chain, and both quantified conditions collapse to a single root test.

\begin{introproposition}{prop:prime-power-collapse}
Let $n=p^m$, where $p$ is prime and $m\geq2$, and let $\pi\in\SymGroup(n)$.
\begin{enumerate}
\item The permutation $\pi$ admits an increasing $k$-root for every nontrivial proper divisor $k$ of $n$ if and only if it admits an increasing $p$-root.
\item The permutation $\pi$ admits an increasing $k$-root for at least one nontrivial proper divisor $k$ of $n$ if and only if it admits an increasing $p^{m-1}$-root.
\end{enumerate}
\end{introproposition}

When $p=2$, both extremal root conditions are tractable: the universal problem reduces to increasing $2$-root recognition, while the existential problem reduces to partitioning the permutation into increasing pairs, which is a perfect-matching problem.

\begin{introcorollary}{cor:powers-of-two-universal}
On permutations of length $2^m$, with $m\geq2$, both the existential and universal increasing-root problems are polynomial-time solvable.
\end{introcorollary}

The above powers-of-two regime contrasts sharply with the prime-square hardness theorem (Theorem~\ref{theorem:prime-square-hardness}). Both $2^m$ and $p^2$ have linearly ordered divisor lattices, yet the quantified problems are polynomial-time solvable on the former and $\NP$-complete on the latter when $p$ varies. The shape of the divisor lattice governs the logical dependencies among root conditions, but does not alone determine their computational difficulty.

\medskip

Section~\ref{section:simultaneous-roots} also offers a first investigation of which upward-closed subsets of the divisor lattice can occur as sets of admissible increasing roots. Exhaustive enumeration at length $n=12$ shows that every upward-closed subset can occur, motivating a general characterization problem.

\subsection{Organization of the paper}

Section~\ref{section:increasing-2-roots} establishes the component-balancing criterion for increasing $2$-roots and its consequences. Section~\ref{section:increasing-k-root} studies prescribed increasing roots, including parameterized complexity, fixed-length hardness, and pattern-avoidance restrictions. Section~\ref{section:hardness} proves the existential and universal hardness results. Section~\ref{section:simultaneous-roots} investigates refinement, divisor arithmetic, and simultaneous root conditions. Section~\ref{section:concluding-remarks} discusses open questions.

%%%%%%%%%%%%%%%%%%%%%%%%%%%%%%%%%%%%%%%%%%%%%%%%%%%%%%
% Increasing 2-roots
%%%%%%%%%%%%%%%%%%%%%%%%%%%%%%%%%%%%%%%%%%%%%%%%%%%%%%

\section{Increasing \(2\)-roots}
\label{section:increasing-2-roots}

We begin with increasing $2$-roots, the first nontrivial case of the problem. 
By definition, a permutation admits an increasing $2$-root exactly when it can be partitioned into two increasing subsequences of the same size. 
It is well-known (and easy to see) that a permutation can be partitioned into two increasing subsequences (without size requirements) if and only if it avoids $321$. Thus, $321$-avoidance is a necessary condition for admitting an increasing $2$-root. 
Below, we exploit the structure of such permutations that arises from their decomposition into sum-indecomposable factors. Doing so, we obtain an $O(n^{3/2})$-time algorithm to decide the existence of an increasing $2$-root. This algorithm will also be used in Section~\ref{section:simultaneous-roots} to recognize universal increasing roots when the permutation length is a power of two.

\subsection{Structural properties of $321$-avoiding permutations and of their permutation graphs}
\label{subsection:PermToGraphs}

Throughout this section, it is helpful to keep in mind two interpretations of our problems and results: in terms of permutations and in terms of their corresponding permutation graphs. We summarize the essential properties of this correspondence  below. 

Recall first that the \emph{permutation graph} $G(\pi)$ of a permutation $\pi\in\SymGroup(n)$ has vertex set $[n]$, with vertices $i<j$ adjacent precisely when $\pi_i$ and $\pi_j$ form an inversion (that is to say, when $\pi_i>\pi_j$). Its independent sets exactly correspond to increasing subsequences of $\pi$. Thus a permutation of even length $n$ admits an increasing $2$-root if and only if $G(\pi)$ admits a proper $2$-coloring with both color classes of size $n/2$. 

The graph $G(\pi)$ is bipartite precisely when $\pi$ avoids $321$. Indeed, a decreasing subsequence of length three gives a triangle in $G(\pi)$. Conversely, if $\pi$ avoids $321$, its entries can be partitioned into two increasing subsequences (e.g., by the classical chain--antichain correspondence). These subsequences form two independent sets of $G(\pi)$, so the graph is bipartite. The additional requirement for an increasing $2$-root is that the two subsequences have equal lengths.

As a consequence, the recognition of permutations admitting an increasing $2$-root reduces to balancing the two sides of the connected components of a bipartite permutation graph. %\todo{GF: peut-être évident pour vous, mais ici (et avant) on va et vient entre inversion graph $G(\pi)$ et permutation graph. Si pertinent, n'utiliser qu'un seul terme? \\MB: Oui, fait.} 
As we shall see, for permutation graphs, these components correspond to \emph{sum-indecomposable factors}, allowing us to exploit the permutation structure without constructing the graph explicitly. 

To this effect, let us start by the definition of direct sums and skew sums of permutations. 
For permutations $\alpha$ and $\beta$ of lengths
$a$ and $b$, respectively, their {\em direct sum}
$\alpha\oplus\beta$ is obtained by placing
$\alpha$ before a copy of $\beta$ whose entries
have been increased by $a$. Their {\em skew sum}
$\alpha\ominus\beta$ is obtained by placing
a copy of $\alpha$ whose entries have been
increased by $b$ before $\beta$. 
For example, $2314\oplus 12 = 231456$ and $2314\ominus 12 = 453612$.

A permutation is sum-indecomposable if it cannot be expressed
as a direct sum of two nonempty permutations.
It is well-known that every permutation has a unique decomposition into sum-indecomposable factors, obtained by cutting after each position $j<n$ for which the first $j$ entries form the set $[j]$. 
For example, the decomposition of $21 5634 897$ into sum-indecomposable factors is $ 21\oplus 3412 \oplus 231$. 

The following lemma relates the connected components of a permutation graph to the direct-sum decomposition of its permutation. 
\editM{Recall that the \emph{left-to-right maxima} of a permutation $\pi$ are its entries $\pi_i$ such that $\pi_i > \pi_j$ for all $j<i$.} 

\begin{lemma}
\label{lem:components-sum-factors}
Let $\pi\in\SymGroup(n)$, and write $\pi=\pi_1\oplus\cdots\oplus\pi_r$ for its decomposition into sum-indecomposable factors. Then the connected components of $G(\pi)$ are precisely the permutation graphs of these factors.

If $\pi$ avoids $321$, the left-to-right maxima and the remaining entries of each factor form a bipartition of its permutation graph.
\end{lemma}

\begin{proof}
A direct sum introduces no inversions between distinct summands. Hence the permutation graph of $\pi$ is the disjoint union of the permutation graphs of its sum-indecomposable factors. It remains to show that the permutation graph of a sum-indecomposable permutation is connected.

We first show that the vertices of every
connected component of $G(\pi)$ form an interval of integers.
Let $C$ be a connected component, and let $a$
and $b$ be the smallest and largest integers corresponding to a vertex of $C$.
Fix $j$ with $a<j<b$. If $j$ belongs to $C$,
there is nothing to prove. Otherwise, a path
in $C$ from $a$ to $b$ must contain an edge
$(u,v)$ with $u<j<v$. By definition of $G(\pi)$, this edge corresponds to an
inversion, hence $\pi_u>\pi_v$. Therefore,
either $\pi_u>\pi_j$ or $\pi_j>\pi_v$.
Thus $j$ is adjacent to $u$ or $v$,
contradicting $j\notin C$.

Consequently, the connected components correspond to consecutive intervals of integers associated with vertices. Since there is no edge between distinct components, every entry of an earlier component is smaller than every entry of a later component. If $G(\pi)$ were disconnected, these intervals would therefore determine a nontrivial direct-sum decomposition of $\pi$. This proves the first assertion.

Now suppose that $\pi$ avoids $321$. Its left-to-right maxima form an increasing subsequence. The remaining entries are also increasing: if two such entries formed a descent, an earlier entry larger than the first would complete a decreasing subsequence of length three. Hence both sets are independent in $G(\pi)$. Applying this observation to each sum-indecomposable factor gives the asserted bipartitions.
\end{proof}

\subsection{Component balancing}
\label{subsection:component-balancing}

The sum-indecomposable factors and their bipartition into two increasing subsequences can be computed in linear time. Indeed, the sum-indecomposable factors are found by scanning $\pi$ and cutting whenever the maximum entry seen so far equals the current position. Moreover, $321$-avoidance can be tested in linear time by checking that the entries which are not left-to-right maxima form an increasing subsequence. When this condition holds, the two increasing subsequences forming each factor can be read directly from the corresponding factor. 
Translating this algorithm on graphs, Lemma~\ref{lem:components-sum-factors} therefore provides a linear-time description of the connected components of a bipartite permutation graph, and their bipartitions. 

We now characterize equitability. 
In a sum-indecomposable permutation that avoids $321$, the bipartition into two increasing subsequences is unique up to the exchange of these two subsequences. 
(This echoes the fact that, in a connected bipartite graph, the bipartition is unique up to exchanging its sides.) Thus, for any $321$-avoiding permutation $\pi$, every bipartition of $\pi$ into two increasing subsequences is obtained by independently choosing the orientation of the bipartition of each sum-indecomposable factor of $\pi$. The only remaining question is whether these choices can make the two global increasing subsequences equally large.
%Thus every proper $2$-coloring of $G(\pi)$ is obtained by independently choosing the orientation of the bipartition of each connected component. The only remaining question is whether these choices can make the two global color classes equally large.

\begin{proposition}[Component-balancing criterion]
\label{prop:component-balancing}
Let $\pi$ be a permutation of even length $n$, and let $C_1,\ldots,C_r$ be the sum-indecomposable factors of $\pi$. Then $\pi$ admits an increasing $2$-root if and only if $\pi$ avoids $321$ and, for one and hence every choice of bipartitions
$(A_i,B_i)$, $1\leq i\leq r$, of its factor into two increasing subsequences, there exist signs $\varepsilon_1,\ldots,\varepsilon_r\in\{-1,+1\}$ such that $\sum_{i=1}^r\varepsilon_i(|A_i|-|B_i|)=0$.
%Let $\pi$ be a permutation of even length $n$, and let $C_1,\ldots,C_r$ be the connected components of $G(\pi)$. Then $\pi$ admits an increasing $2$-root if and only if $G(\pi)$ is bipartite and, for one and hence every choice of bipartitions $(A_i,B_i)$ of its components, there exist signs $\varepsilon_1,\ldots,\varepsilon_r\in\{-1,+1\}$ such that $\sum_{i=1}^r\varepsilon_i(|A_i|-|B_i|)=0$.
\end{proposition}

\begin{proof}
We have already seen that avoidance of $321$ is a necessary condition for admitting an increasing $2$-root. 
Suppose that $\pi$ avoids $321$, and fix a bipartition $(A_i,B_i)$, $1\leq i\leq r$, into two increasing subsequences for each sum-indecomposable factor $C_i$ of $\pi$. Since these factors correspond to connected components of $G(\pi)$, there are only two choices for this bipartition: either $(A_i,B_i)$ or $(B_i,A_i)$. Conversely, choosing one of these orientations independently for each factor gives a bipartition of the whole permutation $\pi$ into two increasing subsequences. 

Let $\varepsilon_i$ encode the orientation chosen for factor $C_i$ (with $\varepsilon_i =+1$ encoding the choice of $(A_i,B_i)$ and $\varepsilon_i =-1$ encoding the choice of $(B_i,A_i)$). Let $A$ and $B$ be the resulting increasing subsequences of~$\pi$. Their size difference is $|A|-|B|=\sum_{i=1}^r\varepsilon_i(|A_i|-|B_i|)$. Since $|A|+|B|=n$, the two resulting increasing subsequences of $\pi$ have the same length precisely when this difference is zero.

Finally, exchanging $(A_i,B_i)$ for $(B_i,A_i)$  inside any factor negates its contribution, which can be absorbed by changing the corresponding sign. Thus the condition is independent of the chosen bipartitions.
\end{proof}

%\begin{proof}
%Suppose that $G(\pi)$ is bipartite, and fix a bipartition $(A_i,B_i)$ of each connected component. Since each component is connected, every proper $2$-coloring restricts to either $(A_i,B_i)$ or $(B_i,A_i)$ on that component. Conversely, choosing one of these orientations independently for each component gives a proper $2$-coloring of the entire graph.
%
%Let $\varepsilon_i$ encode the orientation chosen for component $C_i$, and let $X,Y$ be the resulting color classes. Their size difference is $|X|-|Y|=\sum_{i=1}^r\varepsilon_i(|A_i|-|B_i|)$. Since $|X|+|Y|=n$, the coloring is equitable precisely when this difference is zero.
%
%Finally, exchanging the sides of any component bipartition negates its contribution, which can be absorbed by changing the corresponding sign. Thus the condition is independent of the chosen bipartitions.
%\end{proof}

For each $1\leq i\leq r$, let us define the \emph{imbalance} $d_i$ as the absolute value of $|A_i|-|B_i|$, and let $D=\sum_{i=1}^r d_i$. 
The balancing condition is equivalent to selecting a subset of the $d_i$'s whose sum is $D/2$. This target is an integer: since $d_i\equiv |C_i|\pmod 2$, we have $D\equiv n\equiv0\pmod 2$. Moreover, $D\leq n$, because $d_i\leq |C_i|$. 
\editG{Thus the above problem is exactly the classical \textsc{Subset Sum} problem: in \textsc{Subset Sum}, we are given a multiset $S$ of integers (often called {\em weights}) $S=\{w_1, w_2, \dots, w_r\}$ and a target integer \(T\), and the question is to decide whether there exists a subset of $S$ whose weights add up to \(T\). In our case, the weights are the imbalances, and the target integer is $D/2$. Note also that $D/2$ is bounded by the permutation length $n$.
%\todo{definir par ici subset sum}
Consequently, the classical dynamic program solving \textsc{Subset Sum} directly gives us an $O(n^2)$-time algorithm.}

We can however improve the above execution time by grouping equal imbalances. Since their total sum is at most $n$, there are only $O(\sqrt n)$ distinct positive imbalance values. \editG{Since the abovementioned dynamic program for \textsc{Subset Sum} processes each distinct value in $O(n)$ time, it now reaches an execution time of $O(n^{3/2})$\editM{, a result that we spell out in the following statement}.}

%A \textsc{bounded subset sum} dynamic program can process each distinct value in linear time. \todo{linear in $n$ ? \\
%ref à ajouter aussi? TODO pour Guillaume, ou Stéphane}

\begin{corollary}
\label{cor:increasing-2-root-algorithm}
Given a permutation $\pi\in\SymGroup(n)$, one can decide in $O(n^{3/2})$ time whether $\pi$ admits an increasing $2$-root. When it exists, it is also possible to compute \editM{with the same time complexity} the underlying bipartition of $\pi$ into two increasing subsequences of the same length. 
\end{corollary}

\begin{proof}
If $n$ is odd, the answer is negative. Otherwise, test whether
$\pi$ avoids $321$ and, if so, compute its sum-indecomposable
factors together with their bipartitions and imbalances.
As discussed at the start of Section~\ref{subsection:component-balancing}, this preprocessing
takes $O(n)$ time. If $\pi$ contains $321$, the answer is negative.

Let $D$ be the sum of the imbalances of the factors.
\editM{By Proposition~\ref{prop:component-balancing} and the considerations following its proof,
$D$ is even and the problem reduces to selecting factors whose imbalances sum
to $D/2$. }
%By Proposition~\ref{prop:component-balancing} and the considerations following its proof,
%the problem reduces to selecting factors whose imbalances sum
%to $D/2$. 
%Thus, if $D$ is odd, the answer is negative; 
If $D=0$, any choice of 
orientations of the factor bipartitions %\editM{into two global sequences}
gives the required 
%decomposition.
\editM{bipartition of $\pi$ into two increasing subsequences of the same length.}

Assume henceforth that $D$ is positive and even. Discard
zero imbalances, and let $c_w$ denote the multiplicity of
each distinct positive imbalance $w$. \editG{In the following, we also refer to imbalances as \emph{weights}, in accordance with the usual \textsc{Subset Sum} terminology. By Proposition~\ref{prop:component-balancing} and the considerations following its proof,} we must decide whether
there exist integers $x_w$ satisfying $0\le x_w\le c_w$
for every $w$ and
\(\sum_w wx_w=D/2\).
Let $s$ be the number of distinct positive \editG{weights}. %imbalances.
Since each occurs at least once and their total sum is at
most $n$, we have $1+2+\cdots+s\le n$, and therefore
$s=O(\sqrt n)$.

We process the distinct positive \editG{weights} %imbalances 
one at a time.
After processing some weights, let $R[q]$ indicate whether
the sum $q$ is attainable \editM{(\emph{i.e.}, can be obtained by summing a subset of the weights already processed with an available multiplicity)}, %using the weights processed so far, 
for $0\le q\le D/2$. %todo{ou version plus précise dans la old proof}. % et commentée ci-dessous
% \editM{(attainable \emph{i.e.}, can be obtained by summing a subset of the weights already processed with an available multiplicity)}
Initially, \editM{before any weight has been processed,} only $R[0]$ is true.
When processing a weight $w$ with multiplicity~$c_w$, \editM{the updated entry of $R$ at $q$ is true precisely when $R[q-jw]$ is true for some integer $j$ satisfying $0\leq j\leq c_w$ and $jw\leq q$. Therefore, }\editG{in order to update $R$, we use a separate Boolean array $R'$ which satisfies}
%the updated array $R'$ satisfies
\begin{equation}
R'[q]=
\bigvee_{j=0}^{\min\{c_w,\lfloor q/w\rfloor\}}
R[q-jw].
\label{eq:recR}
\end{equation}

\editM{We now argue that} this update can be performed in $O(D)$ time. For each
residue $r\in\{0,\ldots,w-1\}$ with $r\le D/2$,
consider the subsequence \editM{$R_r$} of $R$ formed by the entries
$R[r+tw]$, in increasing order of $t$, with
$r+tw\le D/2$. For an index $q=r+tw$, the recurrence~\eqref{eq:recR}
examines the entries $R[r+(t-j)w]$, where
$0\le j\le\min\{c_w,t\}$. These entries are consecutive
in the subsequence 
\editM{$R_r$}%\editM{of $R$} associated with $r$
\editM{, where it forms} %and form 
a sliding window of length at most $c_w+1$.
Maintaining the number of true entries in this window
allows each entry of $R'$ to be computed in constant
time. Since the subsequences~\editM{$R_r$} associated with the different residues~\editM{$r$}
partition the indices
$0,\ldots,D/2$, the entire update takes $O(D)$ time.
We then replace $R$ by $R'$. %\todo{GF: $R$ est de taille $D/2$}

There are $O(\sqrt n)$ distinct positive weights, each requiring $O(D)=O(n)$ time \editG{for updating $R$}. Thus, including preprocessing,
the total running time is therefore $O(n^{3/2})$.
The algorithm accepts precisely when $R[D/2]$ is true.

\editG{In case it accepts, the above algorithm can also be used to provide a witnessing bipartition} without modifying the asymptotic time bound.
During each update, when a
sum becomes attainable for the first time,
record the preceding sum and the number of
components of the current selected imbalance.
Backtracking from $D/2$ then determines a
subset of components whose imbalances sum
to $D/2$. Orient the bipartition of each
component according to this selection.
The resulting bipartition partitions $\pi$ into two increasing subsequences of the same length, %so two color classes have equal
%size and are independent in $G(\pi)$, so
which provide the required increasing $2$-root.
\end{proof}

For illustration, return to the permutation $\pi=345162$ from the introduction. Its permutation graph is the complete bipartite graph $K_{4,2}$ from which one edge has been removed; it is thus connected and bipartite (equivalently, $\pi$ avoids $321$ and is sum-indecomposable), with imbalance $4-2=2$. Since there is only one component, this imbalance cannot be canceled by choosing its orientation. Thus $\pi$ has no increasing $2$-root, although it avoids $321$.

\subsection{Structured subclasses of \texorpdfstring{\(\Av(321)\)}{Av(321)}}
\label{subsec:structured-classes}

The component-balancing criterion applies to every $321$-avoiding permutation, relating the structure of its sum-indecomposable factors to the existence of an increasing $2$-root. Lemma~\ref{lem:components-sum-factors} allows for an interpretation of this criterion in the language of permutation graphs, providing a direct connection to equitable coloring. 
For certain subclasses of $\Av(321)$, the sum-indecomposable factors (equivalently, the connected components of the permutation graphs) have particularly simple forms, making their imbalances explicit.

We consider the nested classes $\Av(231,312,321)\subsetneq\Av(231,321)\subsetneq\Av(2413,3142,321)$. Their nontrivial permutation-graph components form a natural hierarchy of bipartite structures: edges, stars, and complete bipartite graphs, respectively.

For $m\geq1$, let $\delta_m=m\,1\,2\,\cdots\,(m-1)$, with $\delta_1=1$. For $m\geq2$, we have $\delta_m=\INCREASING_1\ominus\INCREASING_{m-1}$.

\begin{proposition}
\label{prop:structured-321-components}
Let $\pi\in\Av(321)$.
\begin{enumerate}
\item If $\pi\in\Av(231,312,321)$, then every sum-indecomposable factor of $\pi$ is either $1$ or $21$. Thus the components of $G(\pi)$ are isolated vertices and edges.
\item If $\pi\in\Av(231,321)$, then every sum-indecomposable factor of $\pi$ is of the form $\delta_m$, with $m\geq1$. Thus the components of $G(\pi)$ are isolated vertices and stars.
\item If $\pi\in\Av(2413,3142,321)$, then every sum-indecomposable factor of $\pi$ is either $1$ or $\INCREASING_a\ominus\INCREASING_b$, with $a,b\geq1$. Thus the components of $G(\pi)$ are isolated vertices and complete bipartite graphs.
\end{enumerate}
\end{proposition}

\begin{proof} 
\editM{These assertions follow easily by standard arguments on pattern-avoiding permutations, appearing for instance in the foundational work of~\cite{SimionSchmidt1985} (see in particular their Propositions~7 and~15, up to symmetries, for the first two assertions).}

For the first assertion, recall that permutations avoiding $231$ and $312$ are layered permutations, that is, direct sums of decreasing permutations. Avoiding $321$ restricts these decreasing factors to lengths at most two.

For the second assertion, let $\sigma$ be a sum-indecomposable permutation in $\Av(231,321)$ of length $m\geq2$, and let its maximum $m$ occur in position $j$. If $j>1$, every entry preceding $m$ must be smaller than every entry following it; otherwise, those two entries together with $m$ would form a $231$ pattern. Since all entries preceding $m$ are also smaller than $m$, the prefix preceding $m$ would constitute a nonempty proper direct-sum factor, contrary to sum-indecomposability. Hence $j=1$. The remaining entries must be increasing, since any descent among them would form a $321$ pattern together with the initial maximum. Thus $\sigma=\delta_m$.

For the third assertion, recall that the
permutations avoiding $2413$ and $3142$
are precisely the separable permutations 
(see e.g.~\cite{BBL98}). Every separable permutation
of length at least two is a direct sum
or a skew sum of two nonempty separable
permutations. Consequently, a nontrivial
sum-indecomposable separable permutation
$\sigma$ must admit a decomposition
$\sigma=\alpha\ominus\beta$, where
$\alpha$ and $\beta$ are nonempty.
Since $\sigma$ avoids $321$, both
$\alpha$ and $\beta$ must be increasing:
a descent in either summand, together
with an entry of the other summand,
would form a decreasing subsequence
of length three. Hence
$\sigma=\INCREASING_a\ominus
\INCREASING_b$ for some $a,b\geq1$.

Finally, $G(1)=K_1$, $G(21)=K_2$, $G(\delta_m)=K_{1,m-1}$ for $m\geq2$, and $G(\INCREASING_a\ominus\INCREASING_b)=K_{a,b}$. The graph descriptions follow.
\end{proof}

The proposition makes the component imbalances explicit. An isolated vertex has imbalance $1$, an edge has imbalance $0$, a star $K_{1,m-1}$ has imbalance the absolute value of $m-2$, and a complete bipartite graph $K_{a,b}$ has imbalance the absolute value of $a-b$. Substituting these values into Proposition~\ref{prop:component-balancing} yields the following criteria.

\begin{corollary}
\label{cor:structured-321-roots}
Let $\pi\in\Av(321)$.
\begin{enumerate}
\item Every permutation of even length in $\Av(231,312,321)$ admits an increasing $2$-root.
\item If $\pi\in\Av(231,321)$ and $\pi=\delta_{m_1}\oplus\cdots\oplus\delta_{m_t}$, then $\pi$ admits an increasing $2$-root if and only if there exist signs $\varepsilon_1,\ldots,\varepsilon_t\in\{-1,+1\}$ such that $\sum_{i=1}^t\varepsilon_i(m_i-2)=0$.
\item Suppose that $\pi\in\Av(2413,3142,321)$. 
\editM{Let us denote by $s$ its number of sum-indecomposable factors that are singletons, 
let $I$ be the set of its non-singleton sum-indecomposable factors, and for each $i\in I$, 
let us write the corresponding factor as $\INCREASING_{a_i}\ominus\INCREASING_{b_i}$}.
Then $\pi$ admits an increasing $2$-root if and only if there exist signs $\varepsilon_i\in\{-1,+1\}$ for $i\in I$ and $\eta_1,\ldots,\eta_s\in\{-1,+1\}$ such that $\sum_{i\in I}\varepsilon_i(a_i-b_i)+\sum_{j=1}^s\eta_j=0$.
\end{enumerate}
\end{corollary}

\begin{proof}
For the first assertion, write $\pi$ as a direct sum of $s$ singleton factors and $t$ factors equal to $21$. Then the length of $\pi$ is $|\pi|=s+2t$. If $|\pi|$ is even, then $s$ is also even. Every factor $21$ contributes one entry to each increasing subsequence, while the singleton factors can be divided equally between the two increasing subsequences. Thus an increasing $2$-root exists.

For the second assertion, each factor $\delta_{m_i}$ contributes a signed imbalance of $m_i-2$. This includes $m_i=1$, for which the factor is a singleton and the imbalance has absolute value one. The criterion follows from Proposition~\ref{prop:component-balancing}.

For the third assertion, each non-singleton factor contributes a signed imbalance of $a_i-b_i$, while each singleton contributes either $1$ or $-1$. Again, the component-balancing criterion gives the stated condition.
\end{proof}

The first class therefore has no obstruction beyond the parity of its length. In the second class, genuine balancing constraints already appear: for example, $\delta_4=4123$ has a single sum-indecomposable factor with bipartition sizes one and three, so it admits no increasing $2$-root. The third class allows arbitrary complete bipartite components, with imbalances determined by the differences of their two part sizes.

These specializations do not improve the general complexity bound, but they give explicit descriptions of increasing $2$-root feasibility in terms of the sum-indecomposable factors. 

The essential feature of the case $k=2$ is the rigidity of connected bipartite graphs: each component contributes a single imbalance, and its only freedom is a choice of sign. For $k\geq3$, even a component whose proper colorings have a fixed class-size profile up to permutation may offer several choices about which color receives which contribution. The gadgets used later in the proof of Theorem~\ref{theorem:w1-hardness-general} illustrate this phenomenon: one color receives a large contribution, while each of the other $k-1$ colors receives one entry. Choosing the exceptional color independently in each component encodes a bin packing instance.

There is also a second source of flexibility. A connected graph may admit proper colorings with genuinely different class-size profiles. For example, the permutation $\pi=24153$ has permutation graph $P_5$, which admits proper $3$-colorings with profiles $(3,1,1)$ and $(2,2,1)$. Thus, for larger numbers of factors, balancing the contributions of components becomes a multidimensional problem, potentially involving a choice among different profiles. The next section shows that the resulting difficulty persists even for highly restricted permutation classes.

%%%%%%%%%%%%%%%%%%%%%%%%%%%%%%%%%%%%%%%%%%%%%%%%%%%%%%
% Complexity of increasing roots
%%%%%%%%%%%%%%%%%%%%%%%%%%%%%%%%%%%%%%%%%%%%%%%%%%%%%%

\section{Complexity of increasing $k$-roots}
\label{section:increasing-k-root}

The preceding section established a polynomial-time algorithm for increasing $2$-roots. We now consider the increasing $k$-root problem for an arbitrary (but fixed) number $k$ of subsequences. Given a permutation $\pi\in\SymGroup(n)$ and a positive integer $k$ dividing $n$, we ask whether its entries can be partitioned into $k$ increasing subsequences of common length $m=n/k$. Although the parameters $k$ and $m$ satisfy $km=n$, fixing one or the other has markedly different algorithmic consequences. When $k$ is fixed, we first establish general upper and lower bounds, including a parameterized hardness reduction that will also be useful for the quantified root problems in Section~\ref{section:hardness}. 
When $m$ is fixed, we show that the problem is $\NP$-complete as soon as $m\geq 6$, and polynomial-time solvable for $m=2$ (leaving the cases $m \in \{3,4,5\}$ open). 

We then turn to six restricted variants of the problem (with $k$ as the main parameter): those obtained, for each pattern $\rho$ of length three, by constraining the input permutation to avoiding $\rho$. These small pattern restrictions already exhibit a remarkably varied complexity landscape, from linear-time recognition to $\W[1]$-hardness, with $321$-avoidance occupying an intermediate position for which polynomial-time solvability remains open.

\subsection{General complexity bounds for increasing $k$-root}
\label{subsection:fixed-k}

For arbitrary permutations, processing entries from left to right while recording the lengths and last values of the partial increasing subsequences gives a dynamic program whose exponent depends on the number of subsequences.

\begin{proposition}
\label{prop:dp-id-root}
The increasing $k$-root problem can be solved in time $n^{O(k)}$ on permutations of length $n$. Consequently, parameterized by $k$, the problem belongs to $\XP$.
\end{proposition}

\begin{proof}
If $k$ does not divide $n$, the answer is negative. Otherwise, put $m=n/k$. We process the entries of the input permutation $\pi$ from left to right, maintaining the possible configurations of $k$ increasing partial subsequences, each of length at most $m$.

We represent a nonempty partial subsequence by the pair $(x,\ell)$, where $x$ is its last value and $\ell$ its length, and an empty subsequence by $(0,0)$. A state is the multiset of the $k$ corresponding pairs, represented canonically by sorting them lexicographically. This representation retains all information relevant to subsequent entries: an entry $y$ can be appended to a subsequence precisely when its pair $(x,\ell)$ satisfies $x<y$ and $\ell<m$. Since the subsequences have no prescribed labels, configurations with the same multiset of pairs admit exactly the same extensions.

Initially, the state consists of $k$ copies of $(0,0)$. Suppose that a state $S$ is reachable after processing the first $t$ entries of the input permutation $\pi$, and let $y=\pi_{t+1}$. For each pair $(x,\ell)$ occurring in $S$ with $x<y$ and $\ell<m$, we construct a successor by replacing one occurrence of $(x,\ell)$ with $(y,\ell+1)$ and sorting the resulting pairs. We retain all distinct successor states.

We prove by induction on $t$ that the reachable states after processing the first $t$ entries are exactly the canonical representations of partitions of this prefix into $k$ increasing partial subsequences of length at most $m$. The claim is immediate for $t=0$. Every transition preserves the increasing property and the length bound, so each reachable state represents a valid partition. Conversely, consider any valid partition of the first $t+1$ entries. The entry $\pi_{t+1}$ is the final element of one of its subsequences. Removing this entry yields a valid partition of the preceding prefix, whose state is reachable by induction. Appending $\pi_{t+1}$ to the corresponding subsequence is an allowed transition, so the original partition is represented by a reachable successor state.

After processing all $n=km$ entries, the lengths of the $k$ subsequences sum to $km$, and each is at most~$m$. Hence every subsequence has length exactly $m$. Therefore, $\pi$ admits an increasing $k$-root if and only if at least one state is reachable after the final entry.

Each pair $(x,\ell)$ has at most
$(n+1)(m+1)$ possible values, including
the empty-subsequence marker $(0,0)$.
Since $m\leq n$, the number of canonical
states is at most $(n+1)^{2k}$.
Each state has at most $k$ distinct
successors. A successor can be constructed
and canonicalized in $O(k\log k)$ time
by sorting its pairs. Thus, using a
dictionary to store the reachable states,
the total running time is bounded by
$n^{O(k)}$, as claimed.
\end{proof}

The preceding algorithm shows that problem of recognizing increasing $k$-roots (parametrized by $k$) is in $\XP$. However, we next show that fixed-parameter tractability of this problem is unlikely, using a reduction from a packing problem in which the number of bins is the parameter. The reduction is stated in a slightly more general form than needed here, since its flexibility will also be used in Section~\ref{section:hardness}.

% We use the exact-fill version of \textsc{Unary Bin Packing}. An instance $I=(a_1,\ldots,a_r;B;k)$ consists of positive integers $a_1,\ldots,a_r$ encoded in unary, a capacity $B$, and a number $k$ of bins, with $\sum_{j=1}^r a_j=kB$. It asks whether the items can be partitioned into $k$ groups, each of total size $B$. This version is $\W[1]$-hard parameterized by $k$ and $\NP$-complete, as proved in~\cite{JansenKratschMarxSchlotter2013,GareyJohnson1979}. 
% To obtain the exact-fill version, first reject
% any instance containing an item larger than $B$.
% Write $S=\sum_{j=1}^r a_j$ and assume $r\geq1$.
% If $k\geq r$, the instance is feasible, so it
% can be mapped to a fixed feasible exact-fill
% instance. Otherwise, replace $B$ by
% $\min\{B,S\}$, which preserves feasibility.
% If $S>kB$, map to a fixed infeasible exact-fill
% instance. In every remaining case, add $kB-S$
% unit items. The added items fill precisely the
% unused capacity of any feasible packing;
% conversely, deleting them preserves a packing
% of the original items. Since $k<r$ and $B\leq S$,
% at most $rS$ items are added, which is polynomial
% in the unary input size. The nontrivial branch
% preserves $k$, and the fixed output instances
% have constant numbers of bins, so this is also
% a parameterized reduction. We may therefore
% assume $a_j\leq B$ in the exact-fill instances.

We use the \emph{exact-fill variant} of \textsc{Unary Bin Packing}.
In the standard problem, an instance consists of positive integers (called items) 
$a_1,\ldots,a_r$ encoded in unary, a bin capacity $B$, and a number
$k$ of bins. The question is whether the items can be partitioned
into at most $k$ groups, each of total size at most $B$.
This problem is $\NP$-complete, and $\W[1]$-hard parameterized by $k$ (see~\cite{GareyJohnson1979,JansenKratschMarxSchlotter2013}).
In the \emph{exact-fill variant}, we require the additional condition $\sum_{j=1}^r a_j=kB$,
which forces every bin in a feasible packing to have total size
exactly $B$. In the next two paragraphs, we explain why this restriction preserves both
hardness results.

Consider an instance of the standard problem, and write
$S=\sum_{j=1}^r a_j$. We may assume $r\geq1$ and $k\geq1$.
If some item exceeds $B$, map the instance to a fixed
infeasible exact-fill instance. If $k\geq r$, the instance
is feasible and can be mapped to a fixed feasible exact-fill
instance. Otherwise, $k<r$. Replace $B$ by $\min\{B,S\}$,
which preserves feasibility. If $S>kB$, map the instance
to a fixed infeasible exact-fill instance. In the remaining
case, add $kB-S$ unit items. Any feasible packing of the
original items can be extended to a packing of the augmented
instance by filling the unused capacity of each bin with
unit items. Conversely, deleting these additional items
from a feasible packing of the augmented instance yields
a feasible packing of the original items.

The resulting instance satisfies the exact-fill condition.
Moreover, since $k<r$ and $B\leq S$, at most $rS$ unit
items are added, which is polynomial in the unary input
size. The nontrivial %branch 
\editM{case of the reduction} preserves $k$, while the fixed
output instances have a constant number of bins. Hence
this is both a polynomial-time reduction and a parameterized
reduction. The exact-fill variant is therefore $\NP$-complete
and $\W[1]$-hard parameterized by $k$. In what follows,
we use exact-fill instances $I=(a_1,\ldots,a_r;B;k)$
with $1\leq a_j\leq B$ \editM{(a restriction we can impose w.l.o.g. even on classical \textsc{Unary Bin Packing} instances)} and $\sum_{j=1}^r a_j=kB$.

Our reduction follows a standard approach in which
numerical constraints are encoded by combinatorial
gadgets whose feasible decompositions correspond to
assignments of items to bins. Related constructions
occur in permutation-pattern problems, including
in~\cite{DBLP:conf/cpm/BulteauFJV22}.
In the context of equitable coloring,
\cite{GomesLimaSantos2019} use complete split-graph
gadgets in a parameterized hardness reduction.
We give an explicit permutation construction that
will also yield hardness results under pattern
avoidance.
We use the following notation, in addition to
$\INCREASING_m=12\cdots m$: we write
$\DECREASING_m=m(m-1)\cdots1$ for the decreasing
permutation of length $m$.

\begin{lemma}
\label{lemma:bin-packing-gadget}
Let $I=(a_1,\ldots,a_r;B;k)$ be an instance of the
exact-fill variant of \textsc{Unary Bin Packing},
with $1\leq a_j\leq B$ and
$\sum_{j=1}^r a_j=kB$, and put $m=B+r$.
For every integer $t\geq k$, define
(see also Figure~\ref{fig:unary-bin-packing-construction})
\[
\pi_t(I)=
\left(
\bigoplus_{j=1}^{r}
\bigl(\INCREASING_{a_j+1}
\ominus\DECREASING_{k-1}\bigr)
\right)
\ominus\INCREASING_{(t-k)m}.
\]
Then $\pi_t(I)$ has length $tm$, is computable
in time polynomial in $t$ and the unary input size,
and admits an increasing $t$-root if and only if
$I$ is a feasible instance of the exact-fill variant of \textsc{Unary Bin Packing}.
\end{lemma}

\begin{proof}
Write
$H_j=\INCREASING_{a_j+1}\ominus\DECREASING_{k-1}$ for each $j \in \{1, \dots, r\}$,
let $A=\bigoplus_{j=1}^r H_j$, and put
$Z=\INCREASING_{(t-k)m}$.
We refer to the first block of $H_j$ as its \emph{head},
and to the second as its \emph{tail}; the tail is empty
when $k=1$.
Figure~\ref{fig:unary-bin-packing-construction}
illustrates the construction of
$\pi_t(I)=A\ominus Z$.
The block $Z$ is absent when $t=k$.

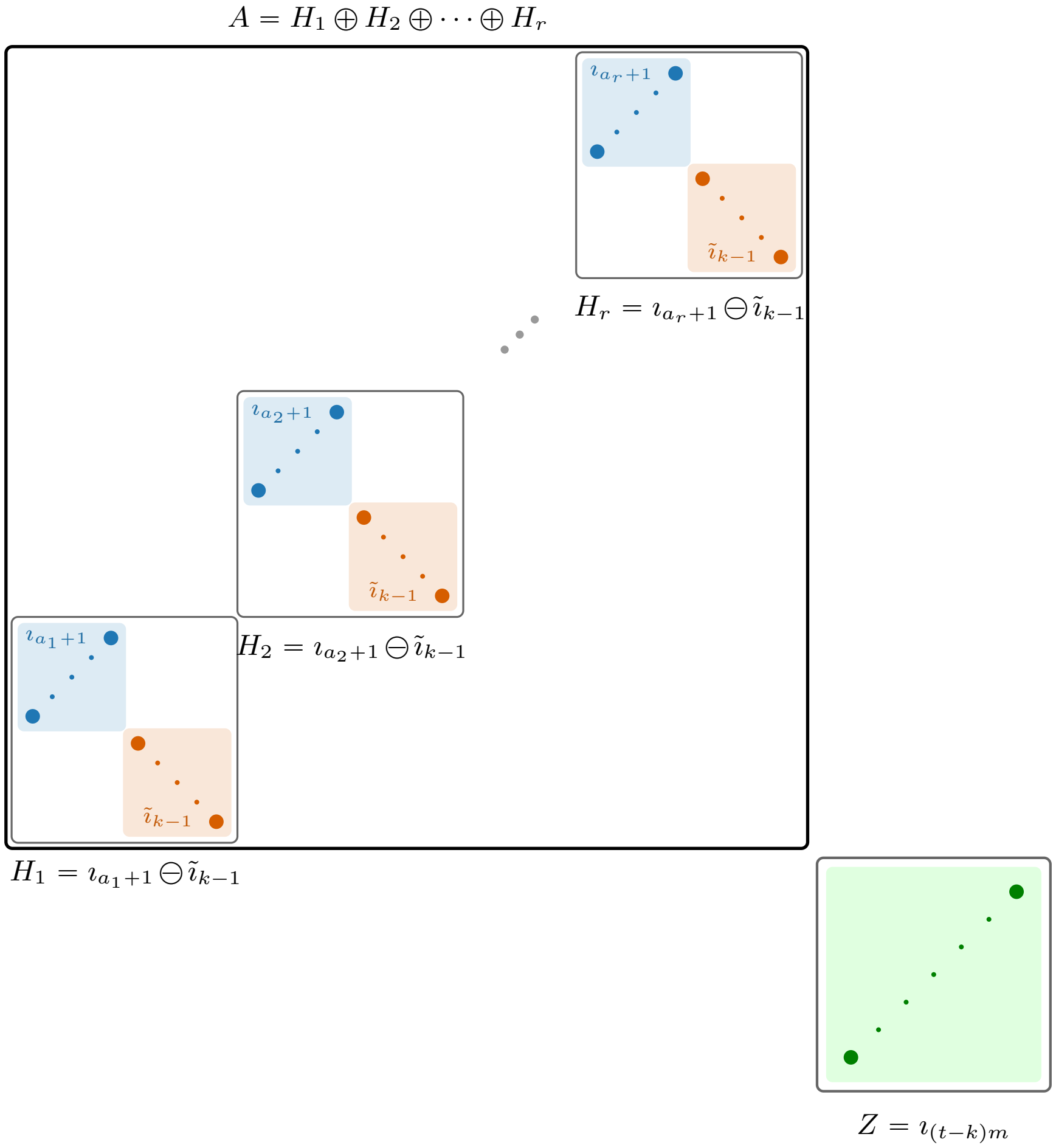
\begin{figure}[t!]
\centering

% #1: x shift
% #2: y shift
% #3: gadget index
% #4: increasing-block label
\newcommand{\drawSigmablock}[4]{%
\begin{scope}[shift={(#1,#2)}]

    % Gadget boundary
    \draw[draw=black!60, line width=0.6pt,
          rounded corners=2pt]
        (0,0) rectangle (3,3);

    % Gadget label
    \node[font=\small,text=black,anchor=north,inner sep=3pt]
        at (1.52,-0.1) {$H_{#3} = \INCREASING_{a_#3+1} \ominus \DECREASING_{k-1}$};

    % ==================================================
    % Increasing head: blue square
    % ==================================================

    \fill[prefixcol!15, rounded corners=2pt]
        (0.08,1.48) rectangle (1.52,2.92);

    % Label in the upper part of the square
    \node[text=prefixcol!90!black,
          anchor=north west, inner sep=1pt,
          font=\scriptsize]
        at (0.13,2.87) {$#4$};

    % Increasing head: symmetric endpoints on the diagonal
    % Blue square: (0.08,1.48) to (1.52,2.92)
    \coordinate (I1) at (0.28,1.68);
    \coordinate (I2) at (1.32,2.72);

    \node[dot=prefixcol] at (I1) {};
    \node[dot=prefixcol] at (I2) {};

    \foreach \i in {1,2,3} {
        \node[tinydot=prefixcol]
            at ($(I1)!\i/4!(I2)$) {};
    }

    % ==================================================
    % Decreasing tail: orange square
    % ==================================================

    \fill[suffixcol!15, rounded corners=2pt]
        (1.48,0.08) rectangle (2.92,1.52);

    % Decreasing tail: symmetric endpoints on the diagonal
    % Orange square: (1.48,0.08) to (2.92,1.52)
    \coordinate (D1) at (1.68,1.32);
    \coordinate (D2) at (2.72,0.28);

    \node[dot=suffixcol] at (D1) {};
    \node[dot=suffixcol] at (D2) {};

    \foreach \i in {1,2,3} {
        \node[tinydot=suffixcol]
            at ($(D1)!\i/4!(D2)$) {};
    }

    % Label in the lower part of the square
    \node[text=suffixcol!90!black,
          anchor=south east, inner sep=1pt,
          font=\scriptsize]
        at (2.47,0.13)
        {$\DECREASING_{k-1}$};

\end{scope}
}

\begin{tikzpicture}[
    scale=.78,
    x=1.05cm,
    y=1.05cm,
    dot/.style={
        circle, fill=#1,
        inner sep=0pt, minimum size=4.5pt
    },
    tinydot/.style={
        circle, fill=#1,
        inner sep=0pt, minimum size=1.5pt
    }
]

\definecolor{prefixcol}{RGB}{31,119,180}
\definecolor{suffixcol}{RGB}{214,94,0}

% ==================================================
% Direct sum A = H_1 + ... + H_r
% ==================================================

\drawSigmablock{0}{0}{1}
    {\INCREASING_{a_1+1}}

\drawSigmablock{3}{3}{2}
    {\INCREASING_{a_2+1}}

% Ellipsis between second and last gadget
\coordinate (G1) at (6.35,6.35);
\coordinate (G2) at (7.15,7.15);

\foreach \i in {1,2,3} {
    \node[
        circle,
        fill=black!40,
        inner sep=0pt,
        minimum size=2.5pt
    ] at ($(G1)!\i/4!(G2)$) {};
}

\drawSigmablock{7.5}{7.5}{r}
    {\INCREASING_{a_r+1}}

% Outer boundary of A
\draw[
    line width=1pt,
    draw=black,
    rounded corners=2pt
]
    (-0.075,-0.075)
    rectangle (10.575,10.575);

\node[font=\small]
    at (5,10.95)
    {$A = H_1 \oplus H_2 \oplus \cdots \oplus H_r$};

% ==================================================
% Additional block Z
% Upper-left corner close to lower-right corner of A
% ==================================================

\begin{scope}[shift={(10.7,-3.3)}]

    \draw[
        draw=black!60,
        line width=0.8pt,
        rounded corners=2pt
    ]
        (0,0) rectangle (3.1,3.1);

    \fill[green!12,rounded corners=2pt]
        (0.12,0.12) rectangle (2.98,2.98);

    \coordinate (Z1) at (0.45,0.45);
    \coordinate (Z2) at (2.65,2.65);

    \node[dot=green!50!black] at (Z1) {};
    \node[dot=green!50!black] at (Z2) {};

    \foreach \i in {1,2,3,4,5} {
        \node[tinydot=green!50!black]
            at ($(Z1)!\i/6!(Z2)$) {};
    }

    \node[anchor=north, font=\small]
        at (1.55,-0.15)
        {$Z=\INCREASING_{(t-k)m}$};

\end{scope}

\end{tikzpicture}

\caption{
Schematic view of the permutation 
$\pi_t(I)=A\ominus Z$,
where $A=H_1\oplus\cdots\oplus H_r$ and
$H_j=\INCREASING_{a_j+1}
\ominus\DECREASING_{k-1}$.
Each gadget $H_j$ has an increasing head of length
$a_j+1$ and a decreasing tail of length $k-1$.
The additional increasing block
$Z=\INCREASING_{(t-k)m}$ lies below and to the
right of $A$, so no increasing subsequence
meets both blocks.
When $t=k$, the block $Z$ is empty and
$\pi_k(I)=A$ avoids $312$.
Ellipses indicate portions of variable length.
}
\label{fig:unary-bin-packing-construction}
\end{figure}

We first observe that the construction has length $tm$
and can be performed in time polynomial in $t$ and
the unary input size. Indeed, since $|H_j|=a_j+k$,
we have $|A|=\sum_j a_j+rk=k(B+r)=km$,
and hence $|\pi_t(I)|=tm$. The polynomiality
of the construction directly follows from its size.

We make a few simple observations. No increasing
subsequence meets both $A$ and $Z$, since every
entry of $A$ precedes and exceeds every entry of $Z$.
Increasing subsequences from different summands of
$A$ can be concatenated. Finally, every increasing
subsequence of $H_j$ is contained in its head or
consists of a single tail entry.

Suppose that $I$ is feasible, and let
$T_1,\ldots,T_k$ partition $[r]$ with
$\sum_{j\in T_s}a_j=B$ for every $s\in[k]$.
We construct $k$ increasing subsequences
$C_1,\ldots,C_k$ of $A$ as follows.
For each $j\in T_s$, assign the entire head
of $H_j$ to $C_s$, and distribute the $k-1$
tail entries bijectively among the $k-1$ other subsequences $C_u$, with $u\neq s$.
Each $C_s$ so constructed is an increasing subsequence because $A$ is
a direct sum, and
\[
|C_s|=\sum_{j\in T_s}(a_j+1)+(r-|T_s|)
=r+\sum_{j\in T_s}a_j =r+B=m.
\]
The increasing block $Z$ can be partitioned
into $t-k$ increasing subsequences of length $m$.
Together these give an increasing $t$-root of $\pi_t(I)$.

Conversely, suppose that $\pi_t(I)$ admits an
increasing $t$-root. Since no increasing
subsequence meets both $A$ and $Z$, every
increasing subsequence of this root is contained entirely in
one of these blocks. As $|A|=km$ and every
increasing subsequence has length $m$, exactly $k$ increasing subsequences of length $m$
partition $A$. Denote them by $C_1,\ldots,C_k$.

Fix $j\in[r]$. The $k-1$ entries of the
tail of $H_j$ form a decreasing subsequence,
so they must belong to $k-1$ distinct increasing subsequences.
There is therefore a unique increasing subsequence
$C_{\tau(j)}$ containing no tail entry of
$H_j$. Every head entry precedes and exceeds
every tail entry of the same gadget, so an
increasing subsequence cannot contain both types of entries.
Consequently, all $a_j+1$ head entries
must belong to $C_{\tau(j)}$.

Put $T_s=\{j\in[r]:\tau(j)=s\}$. These sets
partition $[r]$. For each $s$, the increasing subsequence 
$C_s$ receives the entire head of $H_j$
when $j\in T_s$, and exactly one tail entry
otherwise. Consequently,
\[
m=|C_s|=\sum_{j\in T_s}(a_j+1)+(r-|T_s|)
=r+\sum_{j\in T_s}a_j.
\]
Since $m=B+r$, we obtain
$\sum_{j\in T_s}a_j=B$.
Thus $T_1,\ldots,T_k$ form a feasible packing.
\end{proof}

\begin{theorem}
\label{theorem:w1-hardness-general}
The increasing $k$-root problem is $\W[1]$-hard
when parameterized by $k$ and $\NP$-complete
when $k$ is part of the input.
\end{theorem}

\begin{proof}
Given an instance
$I=(a_1,\ldots,a_r;B;k)$ of the exact-fill
variant of \textsc{Unary Bin Packing},
construct $\pi_k(I)$ as in
Lemma~\ref{lemma:bin-packing-gadget}, with $t=k$.
The lemma gives $|\pi_k(I)|=k(B+r)$
and shows that $\pi_k(I)$ admits an increasing
$k$-root if and only if $I$ is feasible.
Since the item sizes are encoded in unary,
the construction is polynomial-time and
preserves the parameter $k$.
The claimed hardness results follow from
those of the exact-fill variant of
\textsc{Unary Bin Packing}.
Membership in $\NP$ is immediate: a partition
into $k$ increasing subsequences of length
$n/k$ is a polynomial-size certificate.
\end{proof}

Thus the \XP\xspace upper bound cannot in general be improved to a fixed-parameter algorithm unless $\FPT=\W[1]$. Notice that the reduction is expressed entirely in terms of permutations; we shall see in Section~\ref{subsection:length-three-patterns} that the resulting permutations satisfy a strong pattern-avoidance restriction.

\subsection{\editM{Fixing the subsequence length instead of the number of subsequences}}

A different picture emerges when we fix the common subsequence length $m$ instead of the number of subsequences. The \XP\xspace  algorithm from Proposition~\ref{prop:dp-id-root} gives no polynomial-time guarantee, since $k=n/m$ may grow linearly with $n$. In fact, fixing $m$ does not generally make recognition tractable. This follows from the hardness of \textsc{Bounded Coloring} on permutation graphs, proved by~\cite{Jansen2003}, using isolated vertices to enforce equal color-class sizes.

\begin{proposition}
\label{prop:fixed-factor-length-hardness}
For every fixed integer $m\geq6$, deciding whether a permutation $\pi$ of length $n$, with $m\mid n$, admits an increasing $(n/m)$-root is $\NP$-complete.
\end{proposition}

\begin{proof}
We reduce from \textsc{Bounded Coloring} on permutation graphs, which is $\NP$-complete for every fixed bound $m\geq6$, see~\cite{Jansen2003}. An instance of \textsc{Bounded Coloring} consists of a permutation graph $G$ on $N$ vertices and an integer $k$, and asks whether $G$ admits a proper coloring with at most $k$ color classes, each of size at most $m$.

We may assume that $k\geq1$ and $N\geq1$.
If $N>km$, the instance is negative, and
we map it to a fixed negative instance
of the target problem. If $k>N$, the
instance is positive, and we map it to
a fixed positive instance. Hence we
may assume $N\leq km$ and $k\leq N$.
A permutation representation $\sigma$
of $G$ can be found in polynomial time
using a permutation-graph recognition
algorithm, \emph{e.g.} by~\cite{McConnellSpinrad1999}.
Construct
$\pi=\sigma\oplus\INCREASING_{km-N}$,
omitting the second summand when $km=N$.

The added entries occur after all entries of $\sigma$ and are larger. They therefore participate in no inversions, so $G(\pi)$ is obtained from $G$ by adding $km-N$ isolated vertices. Moreover, $|\pi|=km$.

Suppose that $G$ admits a coloring with at most $k$ classes, each of size at most $m$. Adding empty classes if necessary, we obtain $k$ classes whose total unused capacity is $km-N$. The isolated vertices can be distributed among them so that every class has size exactly $m$. This gives an increasing $k$-root of $\pi$.

Conversely, suppose that $\pi$ admits an increasing $k$-root. Restricting its $k$ increasing subsequences to the entries of $\sigma$ gives a partition of $\sigma$ into at most $k$ increasing subsequences, each of length at most $m$. This yields a feasible bounded coloring of $G$.

The construction is polynomial-time because $m$ is fixed and $k\leq N$. Membership in \NP\xspace is immediate.
\end{proof}

Thus the problem belongs to $\XP$ and is $\W[1]$-hard when parameterized by the number $k$ of subsequences, but is para-$\NP$-hard when parameterized by their common length $m$ \editG{(i.e., remains \NP-hard even when $m$ is a constant)}. In particular, an $\XP$ algorithm parameterized by $m$ would imply $\P=\NP$. 

\medskip

\editM{While Proposition~\ref{prop:fixed-factor-length-hardness} shows hardness when the fixed subsequence length is $m \geq 6$, it does not answer the question for $m\in \{2,3,4,5\}$. As shown below, the case of subsequences of length $2$ is easily seen to be solvable in polynomial time. The complexity for $m\in \{3,4,5\}$ is however not settled by our results.}

\editM{
\begin{proposition} 
\label{prop:m=2}
Given a permutation $\pi$, it can be decided in polynomial time (in $n=|\pi|$) whether $\pi$ can be partitioned into increasing subsequences of length $2$. 
\end{proposition}
}

\begin{proof}
\editM{The decision problem considered here consists in partitioning
the entries of $\pi$ into increasing pairs. \editM{Denote by $H(\pi)$ the complement of the permutation graph of $\pi$, with vertices identified by the integers from $1$ to $n = |\pi|$, 
and an edge joining $i<j$ when $\pi_i<\pi_j$}. An edge of $H(\pi)$ corresponds to an increasing pair, so a partition into increasing pairs is precisely a perfect matching in $H(\pi)$. Since perfect matching can be decided in polynomial time \editG{(see e.g.~\cite{MicaliVazirani1980})}, we obtain the claimed result.}
\end{proof}

%The case $m=2$ is polynomial-time solvable by perfect matching \editM{(on the complement of the corresponding permutation graphs -- see also the discussion in Section~\ref{subsubsection:avoiding-123})}, while the complexity for $m\in\{3,4,5\}$ is not settled by these results.

The distinction between the two parameters \editG{$k$ and $m$} will also matter for existential increasing roots. As shown in Section~\ref{section:simultaneous-roots}, existential feasibility can be reduced to testing roots whose common subsequence lengths are prime. Thus the subsequence length arises naturally even when the number of subsequences is not prescribed.

\subsection{\editM{Complexity of increasing $k$-root under pattern-avoidance restrictions}}
%\subsection{Avoiding a pattern of length three}
\label{subsection:length-three-patterns}

Avoiding a single pattern of length three is a natural first test of how structural restrictions affect increasing-root recognition. These are the smallest nontrivial avoidance classes, yet their permutation graphs belong to familiar and substantially different graph families. The resulting algorithmic behaviors are equally diverse: hardness survives in two classes, three others admit polynomial-time recognition, and the sixth admits a subexponential algorithm but \editM{it remains open to determine whether or not the problem can be solved in polynomial time.}
%has unresolved polynomial-time complexity. 
This contrast makes the six classes a useful structural classification rather than merely a collection of special cases.

Let us first recall classical symmetries on permutation: the \emph{reversal} of a permutation $\pi = \pi_1 \pi_2 \cdots \pi_n$ of length $n$ is $\REV(\pi) = \pi_n \cdots \pi_2 \pi_1$, its \emph{complement} is $\COMP(\pi) = (n+1- \pi_1) (n+1- \pi_2) \cdots (n+1- \pi_n)$, and we denote as usual by $\pi^{-1}$ the (functional) inverse of $\pi$ in the symmetric group. Recall that reverse and complement commute, and denote their composition by $\REVCOMP$. In particular, for $\pi$ a permutation of length $n$, $\REVCOMP(\pi)_i=n+1-\pi_{n+1-i}$.

Taking functional inverse and reverse-complementation preserve increasing-root feasibility and group the six patterns of length three into four cases: $\{231,312\}$, $\{132,213\}$, $\{321\}$, and $\{123\}$. The permutation graphs represented by the first pair are trivially perfect, those represented by the second pair are co-trivially perfect, and the remaining two classes correspond to bipartite and co-bipartite permutation graphs, respectively. \editG{(Here a graph is said to be co-bipartite \editM{(resp. co-trivially perfect)} whenever its complement is bipartite \editM{(resp. trivially perfect)}.)} %\todo{TODO GF: mettre une ref classes de graphes (sans déf), probablement à "Graph classes, a survey"} 
Ordinary reversal complements the permutation graph but does not preserve increasing-root feasibility, so there is no reason to expect the same recognition complexity on complementary graph classes.

The following elementary symmetries allow us to treat the paired avoidance classes together.

\begin{lemma}
\label{lemma:reverse-complement}
Let $\pi\in\SymGroup(n)$ and let $k$ divide $n$. Then $\pi$, $\pi^{-1}$, and $\REVCOMP(\pi)$ either all admit an increasing $k$-root or all fail to admit one. Moreover, $\pi\in\Av(312)$ if and only if $\pi^{-1}\in\Av(231)$, and $\pi\in\Av(132)$ if and only if $\REVCOMP(\pi)\in\Av(213)$.
\end{lemma}

\begin{proof}
Suppose that $i_1<\cdots<i_m$ and $\pi_{i_1}<\cdots<\pi_{i_m}$. In $\pi^{-1}$, the entries at positions $\pi_{i_1}<\cdots<\pi_{i_m}$ have values $i_1<\cdots<i_m$. Thus functional inverse transforms every increasing subsequence into an increasing subsequence of the same length, and a partition into increasing subsequences into another partition with the same class sizes.

For reverse-complementation, the corresponding entries occur in the opposite positional order and have their values complemented w.r.t. $n+1$. Reversing both orders preserves the increasing property and the sizes of the subsequences. Both transformations are involutions, so the implications hold in both directions, proving the first claim of the lemma.

Finally, taking functional inverse maps pattern $312$ to $231$, while reverse-complementation maps $132$ to $213$. The avoidance equivalences follow from the corresponding transformations of pattern occurrences, proving the second claim of the lemma.
\end{proof}

\subsubsection{Avoiding $231$ or $312$}
\label{subsubsection:avoiding-231-or-312}

The reduction of Theorem~\ref{theorem:w1-hardness-general} has an additional property:
its output $\pi_k(I)$ avoids $312$. Thus the hardness
result extends directly to this avoidance class,
without modifying the construction. The avoidance
property follows from the structure of the gadgets.

\begin{lemma}
\label{lemma:bin-packing-avoidance}
For every instance $I$ of the exact-fill variant of
\textsc{Unary Bin Packing}, the permutation $\pi_k(I)$
of Lemma~\ref{lemma:bin-packing-gadget} (with $t=k$) avoids $312$.
If $t>k$, then $\pi_t(I)$ contains both $231$ and $312$.
\end{lemma}

\begin{proof}
Each gadget
$H_j=\INCREASING_{a_j+1}\ominus
\DECREASING_{k-1}$
avoids $312$: a triple entirely within either
block is monotone, while a triple meeting both
blocks induces $231$ or $321$.
Since $312$ is sum-indecomposable, their direct
sum $\pi_k(I)=\bigoplus_j H_j$ also avoids $312$.

Now suppose that $t>k$. The final increasing
block $Z$ has length $(t-k)m\geq2$, since
$m=B+r\geq2$. An entry of $A$ followed by
two entries of $Z$ induce $312$.
Moreover, every gadget head has length
$a_j+1\geq2$. Two entries from such a head,
followed by an entry of $Z$, induce $231$.
Thus $\pi_t(I)$ contains both patterns.
\end{proof}

\begin{theorem}
\label{theorem:w1-hardness-312}
The increasing $k$-root problem is $\W[1]$-hard
when parameterized by $k$, even on $\Av(312)$.
It is also $\NP$-complete on this class when
$k$ is part of the input.
\end{theorem}

\begin{proof}
The reduction in Theorem~\ref{theorem:w1-hardness-general}
maps every instance $I$ of the exact-fill variant of
\textsc{Unary Bin Packing} to $\pi_k(I)$, preserves
the parameter $k$, and preserves feasibility.
By Lemma~\ref{lemma:bin-packing-avoidance}, its
output avoids~$312$, and we derive hardness results as in the unrestricted case. 
Membership in $\NP$ also follows as in the unrestricted case.
\end{proof}

Taking functional inverses preserves increasing roots
and maps $\Av(312)$ to $\Av(231)$, giving the
corresponding result for the other class.

\begin{corollary}
\label{cor:w1-hardness-231}
The increasing $k$-root problem is $\W[1]$-hard
when parameterized by $k$, and $\NP$-complete
when $k$ is part of the input, even on $\Av(231)$.
\end{corollary}

\begin{proof}
Apply functional inverse to the instances of
Theorem~\ref{theorem:w1-hardness-312}.
Lemma~\ref{lemma:reverse-complement} shows that
this transformation preserves increasing roots
and maps $\Av(312)$ to $\Av(231)$.
This transformation is polynomial-time and leaves $k$ unchanged, yielding the conclusion.
\end{proof}

\subsubsection{Avoiding $132$ or $213$}
\label{subsubsection:avoiding-132-or-213}

The hardness results above do not extend to 
the permutation classes that are the reverse or the complement of $\Av(312)$ or $\Av(231)$
(which amounts to complementing the corresponding graph classes). For $132$-avoiding permutations, the recursive decomposition around the maximum allows us to compute the minimum number of increasing subsequences needed when their lengths are bounded. This yields a linear-time algorithm, even when $k$ is part of the input.

\begin{theorem}
\label{theorem:132-213-polytime}
The increasing $k$-root problem can be solved in $O(n)$ time on $\Av(132)$ and $\Av(213)$.
\end{theorem}

\begin{proof}
Since $\REVCOMP(132)=213$, by Lemma~\ref{lemma:reverse-complement}, it is enough to prove the statement for $\Av(132)$. 
So, we consider $\pi\in\Av(132)$ of length $n$. If $k$ does not divide $n$, the answer is negative. Otherwise, put~$m=n/k$.

For any permutation $\sigma$, let $\varphi_m(\sigma)$ denote the minimum number of increasing subsequences in a partition of $\sigma$ in which every subsequence has length at most $m$. Then $\pi$ admits an increasing $k$-root if and only if $\varphi_m(\pi)\leq k$. Indeed, an increasing $k$-root gives such a partition. Conversely, a partition of $\pi$ into at most $k$ subsequences of length at most $m$ must consist of exactly $k$ subsequences, each of length $m$, since $|\pi|=km$.

We compute $\varphi_m$ recursively using the recursive decomposition of $132$-avoiding permutations. Let $M$ be the maximum entry of a nonempty permutation $\sigma\in\Av(132)$, and write $\sigma=\alpha\,M\,\beta$. Every entry of $\alpha$ exceeds every entry of $\beta$, since otherwise these entries together with $M$ would form a $132$ pattern. After standardization, this gives $\sigma=(\alpha\oplus1)\ominus\beta$.

For arbitrary permutations $\rho$ and $\tau$, we have $\varphi_m(\rho\ominus\tau)=\varphi_m(\rho)+\varphi_m(\tau)$, because no increasing subsequence can meet both summands of a skew-sum. We also have
\[
\varphi_m(\rho\oplus1)=
\max\left\{\varphi_m(\rho),
\left\lceil\frac{|\rho|+1}{m}\right\rceil\right\}.
\]
Indeed, both quantities on the right are lower bounds. Put $r=\varphi_m(\rho)$. If $|\rho|<rm$, some subsequence in an optimal partition of $\rho$ has length less than $m$, so the new maximum can be appended to it. Otherwise, $|\rho|=rm$, and every subsequence in an optimal partition has length $m$, so the new maximum requires an additional singleton subsequence. In either case, the lower bound is attained.

Consequently,
\begin{equation}
\label{eq:phi-132-recurrence}
\varphi_m(\sigma)=\varphi_m(\beta)+
\max\left\{\varphi_m(\alpha),
\left\lceil\frac{|\alpha|+1}{m}\right\rceil\right\},
\end{equation}
with $\varphi_m(\varepsilon)=0$, \editG{where $\varepsilon$ denotes the empty permutation.}

%\todo[inline]{Paragraphe à rediscuter après relecture plus détaillée\\
%GF: j'ai relu Vendredi 27/11, et c'est OK pour moi. Les "Cartesian trees" (et leur construction en $O(n)$) sont folklore, je n'ai pas vraiment trouvé de ref. \\
%MB : modifié 30/11, à relire}
\editM{As is usual, we apply the recurrence $\sigma=(\alpha\oplus1)\ominus\beta$ recursively to decompose any permutation avoiding $132$ into a binary tree. This tree is known as 
the maximum Cartesian tree of the permutation in the algorithmic literature (see, e.g.,~\cite{Villemin}), and it can be constructed in linear time using a monotone stack. 
Once this tree is given, we can evaluate $\varphi_m$ on the permutations corresponding to its node, from bottom to top. To compute its $\varphi_m$-value, each node of this tree requires only the sizes and $\varphi_m$-values of its children, so the recurrence~\eqref{eq:phi-132-recurrence} can be evaluated in constant time per node. The resulting decision algorithm therefore runs in $O(n)$ time.} 
%Applying this recurrence recursively gives a decomposition tree\todo{MB: on dit decomposition tree ici? ou plutôt \editM{execution tree}} with $n$ nonempty nodes. This is the maximum Cartesian tree\todo{MB: je ne connais pas ce terme...} of the permutation, which can be constructed in linear time using a monotone stack. \todo{MB: euh, ref ? GF: folklore, pas facile de trouver une ref}
%Mathilde : pour moi, c'est la bijection standard entre perm évitant 132 et arbres binaires. Je peux trouver une ref au besoin
%Each node requires\todo{pour faire quoi ?\\ GF: pour calculer la valeur $\varphi_m()$} only the sizes and $\varphi_m$-values of its children, so the recurrence can be evaluated in constant time per node. \todo{MB : pas essayé de m'en convaincre}
%The resulting decision algorithm runs in $O(n)$ time. 
%%%%%%%%%%%%%%%%%%%%%%

A witnessing partition can
also be constructed in linear time.
Process the Cartesian tree \editM{from bottom to top} %bottom-up,
maintaining an optimal partition of each
subtree together with a list of its
subsequences of length less than $m$.
At a node with left subtree~$\alpha$
and right subtree $\beta$, append the
maximum entry to any non-full subsequence
of the partition of $\alpha$, if one exists;
otherwise create a singleton subsequence.
Then combine the resulting collection
with the partition of $\beta$, without
merging subsequences from the two parts.
Using linked lists for the collections
and for the entries of each subsequence,
these operations take constant time
per node. Thus a partition witnessing
feasibility can be recovered in $O(n)$ time.
\end{proof}

Theorem~\ref{theorem:132-213-polytime} therefore
establishes linear-time recognition on
$\Av(132)$ and $\Av(213)$. Although these classes
represent co-trivially perfect graphs, the theorem
applies to the specified permutation classes and
does not, by itself, establish the same running
time for arbitrary permutation representations
of co-trivially perfect graphs.

\subsubsection{Avoiding $321$}
\label{subsubsection:avoiding-321}

The case of $321$-avoiding permutations requires a different approach. Although every such permutation can be partitioned into two increasing subsequences, this does not guarantee a partition into increasing subsequences of a prescribed common length. We show that, whenever an increasing $k$-root exists, one can be chosen with relatively few subsequences using entries from both parts of a fixed increasing decomposition. This structural bound leads to a subexponential recognition algorithm. Whether the problem is polynomial-time solvable on $\Av(321)$ remains open.

Let $\pi\in\Av(321)$, and let $U$ be the subsequence of its left-to-right maxima, with $L$ consisting of the remaining entries. The subsequence $U$ is increasing by definition, and $L$ is increasing as well. Indeed, if two entries of $L$ formed an inversion, an earlier entry larger than the first would complete an occurrence of $321$. We regard $U$ and $L$ as disjoint sets of entries, retaining their original order in $\pi$. An increasing subsequence is called \emph{mixed} if it contains entries from both $U$ and $L$, and \emph{pure} otherwise. Since every subset of $U$ or $L$ is increasing, pure subsequences can be formed freely, subject only to their prescribed lengths.

\begin{example}
Consider the permutation $\pi=315264$, which avoids $321$. Its left-to-right maxima form $U=356$, while the remaining entries form $L=124$. The subsequences $35$ and $124$ are pure, whereas $156$ and $34$ are mixed. Not every choice of entries from both sides gives an increasing subsequence: for instance, $326$ is not increasing.

For $k=3$, the required subsequence length is $m=2$. Since $|U|=3$ is odd, a partition into three pure subsequences of length $2$ is impossible. Thus every increasing $3$-root contains at least one mixed subsequence. Here, one mixed subsequence is sufficient, as witnessed by the partition consisting of $34$, $12$, and $56$.
\end{example}

The key observation is that the number of mixed subsequences can always be bounded in terms of the prescribed subsequence length. This is a general property of equitable colorings of bipartite graphs, independent of permutation structure.

\begin{lemma}
\label{lem:few-mixed-classes}
Let $G=(A,B,E)$ be a bipartite graph on $n=km$ vertices, with a fixed bipartition $(A,B)$. If $G$ admits a proper $k$-coloring in which every color class has size $m$, then it admits such a coloring with at most $\min\{k,m-1\}$ color classes meeting both $A$ and $B$.
\end{lemma}

\begin{proof}
Among all proper $k$-colorings of $G$ with every color class of size $m$, choose one minimizing the number $t$ of classes meeting both sides of the bipartition. Denote these mixed classes by $C_1,\ldots,C_t$, and put $x_i=|C_i\cap A|$. Since each $C_i$ has size $m$ and meets both $A$ and $B$, we have $1\leq x_i\leq m-1$.

We first claim that no nonempty subset $I\subseteq[t]$ satisfies $\sum_{i\in I}x_i\equiv0\pmod m$. Suppose otherwise, and write $\sum_{i\in I}x_i=am$ for some positive integer $a$. Since each $C_i$ has size $m$, the union of these classes contains exactly $am$ vertices from $A$ and $(|I|-a)m$ vertices from $B$. Both $A$ and $B$ are independent sets, so we can repartition this union into $a$ classes of size $m$ contained in $A$ and $|I|-a$ classes of size $m$ contained in $B$. This replaces $|I|$ mixed classes by the same number of pure classes, preserving properness and equitability while reducing the number of mixed classes. This contradicts the choice of the coloring.

Suppose now that $t\geq m$, and consider the partial sums $s_j=x_1+\cdots+x_j$ for $1\leq j\leq m$. By the claim, none of these sums is divisible by $m$. Their residues modulo $m$ therefore belong to the $m-1$ nonzero residue classes. By the pigeonhole principle, two partial sums, say $s_i$ and $s_j$ with $i<j$, have the same residue. Their difference $x_{i+1}+\cdots+x_j$ is then divisible by $m$, contradicting the previously proved claim.

Hence $t\leq m-1$. Since there are only $k$ color classes, we also have $t\leq k$, giving the required bound.
\end{proof}

We now apply the above lemma to $321$-avoiding permutations. Increasing subsequences of $\pi$ correspond to independent sets of its permutation graph $G(\pi)$. Since both $U$ and $L$ are increasing, they form a bipartition $(U,L)$ of this graph. Hence, whenever $\pi$ admits an increasing $k$-root with subsequence length $m=n/k$, it admits one with at most $\min\{k,m-1\}$ mixed subsequences. The algorithm below explicitly constructs only these potentially mixed subsequences, leaving all remaining entries to be grouped into pure subsequences.

\begin{theorem}
\label{thm:321-subexponential}
Let $\pi\in\Av(321)$ have length $n=km$. Whether $\pi$ admits an increasing $k$-root can be decided in time $n^{O(\min\{k,m-1\})}$. In particular, the problem can be solved in time $2^{O(\sqrt n\log n)}$.
\end{theorem}

\begin{proof}
Put $t=\min\{k,m-1\}$. Since $\pi$ avoids $321$, its entries can be partitioned into two increasing subsequences $U$ and $L$. We fix such a partition (e.g., the one putting the left-to-right maxima of $\pi$ in $U$ and the remaining elements in $L$), which can be found in polynomial time. By Lemma~\ref{lem:few-mixed-classes}, if $\pi$ admits an increasing $k$-root, then it admits one in which at most $t$ subsequences contain entries from both $U$ and~$L$. Importantly, this bound holds for the fixed partition $U,L$.

The algorithm searches for such a root without constructing all its subsequences individually. It maintains $t$ distinguished subsequences, intended to accommodate the mixed subsequences, and places all remaining entries into two pools according to their membership in $U$ or $L$. Since both $U$ and $L$ are increasing, each pool can be partitioned into increasing subsequences of length $m$ whenever its cardinality is divisible by $m$. Thus only the distinguished subsequences need to be constructed explicitly.

We process the entries $\pi_1,\ldots,\pi_n$ from left to right by dynamic programming. After processing the first~$i$ entries, a state has the form $((\ell_1,v_1),\ldots,(\ell_t,v_t),r)$. For each $j\in[t]$, the pair $(\ell_j,v_j)$ describes the $j$th distinguished partial subsequence: $\ell_j\in\{0,\ldots,m\}$ is its length, and $v_j$ is its last entry, with $v_j=0$ when $\ell_j=0$. The distinguished subsequences are labeled, so their order in the state is fixed. The parameter $r\in\{0,\ldots,m-1\}$ records, modulo $m$, the number of processed entries assigned to the $U$-pool.

A state is reachable if the processed entries can be distributed among the distinguished subsequences and the two pools as described, with every distinguished subsequence increasing and of length at most $m$. Initially, all subsequences and pools are empty, so the unique state is $((0,0),\ldots,(0,0),0)$.

Suppose that a reachable state has been obtained
after processing $i<n$ entries, and let
$x=\pi_{i+1}$. The algorithm may append $x$ to
any distinguished subsequence $j$ satisfying
$\ell_j<m$ and $v_j<x$, replacing
$(\ell_j,v_j)$ by $(\ell_j+1,x)$ and leaving
$r$ unchanged. Alternatively, it may assign
$x$ to its corresponding pool. Assignment to
the $U$-pool replaces $r$ by $(r+1)\bmod m$;
assignment to the $L$-pool leaves $r$ unchanged.
All other state components are preserved.

The algorithm generates every state obtainable by these transitions, identifying states with identical representations. This identification is valid because the possible continuations depend only on the lengths and last entries of the distinguished subsequences and on the residue $r$. The precise contents of the pools are irrelevant: their entries belong to fixed increasing subsequences, and only their cardinalities modulo~$m$ matter when completing the partition.

After processing all entries, a state is accepting if every distinguished subsequence is either empty or has length $m$, and $r=0$. We show that the algorithm accepts precisely when $\pi$ admits an increasing $k$-root.

Suppose first that an accepting state is reached. Let $q$ be the number of nonempty distinguished subsequences. These are increasing subsequences of length $m$, containing $qm$ entries in total. Since $r=0$, the $U$-pool contains a multiple of $m$ entries. The two pools together contain $n-qm=(k-q)m$ entries, so the $L$-pool also has size divisible by $m$. Partitioning each pool, in its original order, into consecutive groups of $m$ entries therefore gives, together with the distinguished subsequences, exactly $k$ increasing subsequences of length $m$.

Conversely, suppose that $\pi$ admits an increasing $k$-root. By Lemma~\ref{lem:few-mixed-classes}, there exists such a root with at most $t$ subsequences meeting both $U$ and $L$. Assign these mixed subsequences distinct labels in $[t]$. During the scan, the algorithm can assign their entries to the corresponding distinguished subsequences and place all other entries in their respective pools. Every append transition is permitted by the dynamic program because the mixed subsequences are increasing. All remaining subsequences of the chosen root lie entirely in $U$ or entirely in $L$, so each pool receives a multiple of $m$ entries. The resulting final state is accepting.

It remains to bound the running time. Each distinguished subsequence has at most $(m+1)(n+1)$ possible pairs $(\text{length},\text{final value})$ encoding it at some stage of the algorithm, and the residue $r$ has $m$ possible values. Thus, at any stage, the number of states is at most $m((m+1)(n+1))^t$. Each state has at most $t+2$ successors, and the algorithm performs $n$ stages. 
Identifying duplicate states using a dictionary gives a total running time of $n^{O(t)}$. Since $t\leq\min\{k,m-1\}\leq\sqrt{km}=\sqrt n$, this is $2^{O(\sqrt n\log n)}$, as required.
\end{proof}

\editM{Remark that Theorem~\ref{thm:321-subexponential} describes the complexity of the recognition problem. Regarding the computation of the underlying partition, it should be noted that the partition corresponding to the increasing $k$-root, when it exists, can be recovered from an accepting state of the dynamic program in the proof of this theorem, by standard backtracking.}

Equivalently, \textsc{$k$-Equitable Proper Coloring} on bipartite permutation graphs with $n=km$ vertices can be solved in time $n^{O(\min\{k,m-1\})}$, and hence in subexponential time $2^{O(\sqrt n\log n)}$.
%\todo[inline]{MB : je me demande à quel point cet algo s'étend à des graphes bipartis qui ne sont pas nécessairement de permutation. J'ai l'impression qu'il est important d'avoir un ordre total sur les sommets du graphe (=gauche à droite dans les perm), mais je ne sais pas très bien de quelles propriétés on a besoin sur cet ordre total, et s'il pourrait exister pour une famille plus grande de graphes bipartis (voire tous les graphes bipartis). A réfléchir ensemble, potentiellement plus tard, car ce n'est pas essentiel au papier. }

%\todo{TODO SV: biblio sur coloration équitable dans les graphes bipartis}
\begin{corollary}
\label{cor:321-fixed-length}
For every fixed positive integer $m$, recognizing increasing roots with subsequence length~$m$ in $321$-avoiding permutations is polynomial-time solvable, even when the number $k$ of subsequences is part of the input.
\end{corollary}

\begin{proof}
For fixed $m$, the exponent in Theorem~\ref{thm:321-subexponential} is bounded independently of $k$.
\end{proof}

Theorem~\ref{thm:321-subexponential} thus provides polynomial-time algorithms for the increasing root problem restricted to $\Av(321)$ when either the number of subsequences $k$ or their common length $m$ is fixed. The former is already a consequence of Proposition~\ref{prop:dp-id-root}, while the latter contrasts with the general fixed-length hardness of Proposition~\ref{prop:fixed-factor-length-hardness}. When both parameters vary, the theorem gives a subexponential algorithm, but polynomial-time solvability remains open.

A possible route to improving this algorithm is to strengthen the bound on the number of mixed subsequences. Indeed, Lemma~\ref{lem:few-mixed-classes} applies to arbitrary bipartite graphs and does not exploit the additional structure of bipartite permutation graphs.%\todo{GF: je crois que cette phrase rejoint la remarque de MB juste avant le corollaire \\
%MB : elle est "duale", en quelque sorte} 
Suppose that every positive instance of length $n$ admits an increasing $k$-root with at most $b(n)$ mixed subsequences relative to a fixed, polynomial-time computable partition into two increasing subsequences. The dynamic program of Theorem~\ref{thm:321-subexponential} would then run in time $n^{O(b(n))}$. 
 In particular, a constant bound for $b(n)$ would yield a polynomial-time algorithm, whereas a bound of order $O(\log(n))$ would yield a quasipolynomial-time algorithm.
% In particular, a bound of $O(\log n/\log\log n)$ \editG{for $b(n)$} would yield a quasipolynomial-time algorithm, whereas a constant bound would yield a polynomial-time algorithm.
%\todo[inline]{MB: quasi-polynomial est une notion très précise ? \\GF: quasipolynomial revient à une complexité en $2^{O((\log{n})^c)}$ où $c$=constante. Ce qui n'explique pas le $O(\log n/\log\log n)$ pour moi! Demander à Stéphane ! \\
%MB, proposition : \\
%In particular, a constant bound for $b(n)$ would yield a polynomial-time algorithm, whereas a bound of order $O((\log(n)^c)$ for some constant $c$ would yield a quasipolynomial-time algorithm. \\
%Ou commenter cette phrase pour le moment.\\
%SV: Vous avez raison, j'ai corrigé.}
%\todo{TODO SV: regarder cette histoire de $O(\log n/\log\log n)$}
\editM{As the following example illustrates, the fixed bipartition that is chosen can have influence on the number of mixed subsequences.}
\begin{example}
%The number of mixed subsequences depends on the chosen bipartition. 
Consider
$\pi=231564$, with $k=2$ and
$m=3$. Its left-to-right maxima form
$U=2356$, while the remaining entries form $L=14$. Since neither $|U|$ nor
$|L|$ is divisible by $m$, every increasing
$2$-root has at least one mixed subsequence
relative to this bipartition. In fact,
\editM{the only root, which consists} of $234$ and
$156$, has two mixed subsequences.
However, \editM{the bipartition can be changed to allow for a root with no mixed subsequence. 
Indeed, noting that $\pi = 231\oplus231$, we can reverse the
bipartition in the second sum-indecomposable factor, yielding the bipartition of the entries of $\pi$ into the two increasing subsequences $U' =234$ and $L'=156$.}
% the permutation graph has two connected components. Reversing the bipartition of the second component gives the increasing sides $(2,3,4)$ and $(1,5,6)$. 
Relative to this bipartition,
the same root has no mixed subsequences.
Thus the minimum number of mixed
subsequences may depend on the bipartition.
\end{example}

\editM{We also observe, with our next example, that the reduction of the number of mixed subsequences when changing the underlying bipartition is not a phenomenon we can expect in general.}
\begin{example}
Denoting $A=10, B=11, \dots$, consider the permutation $\pi=2356178ABCD4EF9$, with $k=3$ and $m=5$. 
It has a unique partition into three increasing subsequences of length $5$, %\todo{GF: je n'ai pas compris le "up to exchanging the classes" \\ MB formulation changée. C'est mieux ? \\Guillaume relit}, 
which consists \editM{of the triple of sequences $234EF$, $56789$, and $1ABCD$ (in any order).} 
\editM{In addition, the permutation $\pi$ is sum-indecomposable (in other words, its permutation graph is connected), so its bipartition into two increasing subsequences is unique (up to exchanging the two sequences).} All three subsequences \editM{of length $5$ identified above} are mixed relative to that bipartition. This example illustrates that, even allowing the bipartition to vary, it is not possible to reduce the number of mixed subsequences below three in general.
\end{example}

To formulate the structural question that results from the above example,
fix a positive integer $m$. For every permutation
$\pi\in\Av(321)$ of length $n=km$ admitting an
increasing $k$-root, let $t_m(\pi)$ be the minimum
number of mixed subsequences, where the minimum is
taken over all increasing $k$-roots of $\pi$
and all bipartitions of $\pi$ into two increasing subsequences. Define
\[
\mu(m)=\sup\{t_m(\pi):
\pi\in\Av(321),\ m \text{ divides }|\pi|,
\text{ and }\pi\text{ admits an increasing }
(|\pi|/m)\text{-root}\}.
\]
Lemma~\ref{lem:few-mixed-classes} gives
$\mu(m)\leq m-1$, while the preceding example
shows that $\mu(5)\geq3$.
Is $\mu(m)$ bounded by an absolute constant,
or can it grow without bound?

A constant upper bound would immediately yield a polynomial-time algorithm if an appropriate bipartition could also be found efficiently, or if the dynamic program could account for the choices \editM{made in assigning elements of each sum-indecomposable factor to one or the other increasing sequence bipartitioning the $321$-avoiding permutation.}
%of component orientations without increasing its exponent. 
\editM{Enlarging our perspective}, polynomial-time solvability might also be established by an algorithm that does not explicitly track mixed subsequences.

\subsubsection{Avoiding $123$}
\label{subsubsection:avoiding-123}

The remaining class, $\Av(123)$, is tractable for a simpler reason: every increasing subsequence has length at most two. \editM{Thus, an increasing $k$-root can exist only if the length $n$ of the input permutation satisfies $n=km$ and $m\leq2$.}
%Thus, if \editM{the size $n$ of the input permutation satisfies} $n=km$, an increasing $k$-root can exist only when $m\leq2$.
For $m=1$, the answer is always positive. \editM{For $m=2$, we obtain the following as an immediate corollary from Proposition~\ref{prop:m=2}.} 
In particular, the matching argument in the proof of Proposition~\ref{prop:m=2} applies to arbitrary permutations whenever the required subsequence length is two. Thus the tractability of $\Av(123)$ follows because all potentially feasible nontrivial roots in this class have subsequence length two, rather than from a special matching property of the avoidance class.

\begin{corollary}
\label{cor:123-polytime}
\editM{\editG{For any permutation $\pi\in \Av(123)$}, the increasing $k$-root problem is polynomial-time solvable.}
\end{corollary}

%we must partition the entries into increasing pairs. \editM{Denote by $H(\pi)$ the complement of the permutation graph of $\pi$, with vertices identified by the integers from $1$ to \editG{$n$}, %the length of $\pi$}}, and an edge joining $i<j$ when $\pi_i<\pi_j$}. An edge of $H(\pi)$ corresponds to an increasing pair, so a partition into increasing pairs is precisely a perfect matching in $H(\pi)$. Since perfect matching can be decided in polynomial time \editG{(see e.g.~\cite{MicaliVazirani1980})}, we obtain the following result.

%\todo{MB, nouvelle boite : ajouter une ref ici aussi ?}
%\todo[inline]{MB, suite de la boîte dans la marge : ou sinon \editM{Since it is well-known that perfect matching can be decided in polynomial time}}

%\begin{proposition}
%\label{prop:123-polytime}
%\editG{For any permutation $\pi\in \Av(123)$}, the increasing $k$-root problem is polynomial-time solvable.
%\end{proposition}

%\begin{proof}
%If $k$ does not divide $\editM{n=|\pi|}$, the answer is negative. Otherwise, put $m=n/k$. Since $\pi$ avoids $123$, no increasing subsequence has length greater than two. Thus the answer is negative for $m>2$ and positive for $m=1$. For $m=2$, construct $H(\pi)$ and test whether it has a perfect matching. Such a matching exists precisely when the entries can be partitioned into increasing pairs.
%\end{proof}

%%%%%%%%%%%%%%%%%%%%%%%%%%%%%%%%%%%%%%%%%%%%%%%%%%%%%%%%%%%%%%
% Complexity of nontrivial increasing roots
%%%%%%%%%%%%%%%%%%%%%%%%%%%%%%%%%%%%%%%%%%%%%%%%%%%%%%%%%%%%%%

\section{Complexity of nontrivial increasing roots}
\label{section:hardness}

The preceding section considered increasing $k$-roots when the number $k$ of subsequences is prescribed. We now drop this prescription and ask whether a permutation admits a nontrivial increasing root for some, or for every, admissible number of subsequences. 
Although these questions involve the same underlying decompositions, the hardness results for prescribed roots do not immediately apply: a reduction encoding one value of $k$ need not control the roots corresponding to other divisors of the permutation length.

Let $\pi\in\SymGroup(n)$, and write
\(P(n)=\{k:k\mid n,\ 1<k<n\}\) for the set of nontrivial divisors of $n$.
We exclude $k=1$ (which would require $\pi$ itself to be increasing) and $k=n$ (for which a partition into singleton subsequences always exists). The \emph{existential increasing-root problem} asks whether $\pi$ admits an increasing $k$-root for at least one $k\in P(n)$. The \emph{universal increasing-root problem} asks whether it admits an increasing $k$-root for every $k\in P(n)$.

When $n=1$ or $n$ is prime, $P(n)$ is empty. The existential condition is then false, whereas the universal condition holds vacuously. For composite $n$, the universal condition implies the existential one, but the converse need not hold. 

\editG{Before diving into the hardness results of this section, we note an easy observation regarding polynomial cases: whenever the increasing $k$-root problem is solved by an algorithm whose time complexity is polynomial in $n$, then both the existential and the universal version of the problem are also solvable in polynomial time. Indeed, to decide these problems, it is enough to apply the relevant algorithm for each divisor $k$ of $n$. 
This remark applies to the polynomiality results of  Theorem~\ref{theorem:132-213-polytime} and Corollary~\ref{cor:123-polytime}.}

\subsection{Existential and universal root problems}
\label{subsection:quantified-root-problems}

Our main result shows that allowing the number of subsequences to vary does not remove the computational difficulty of recognizing increasing roots.

\begin{theorem}
\label{theorem:existential-universal-hardness}
The existential and universal increasing-root problems are both \NP-complete. Moreover, deciding whether a permutation admits no increasing $k$-root for any nontrivial proper divisor $k$ of its length is \coNP-complete.
\end{theorem}

Both positive problems belong to \NP. For the existential problem, one can exhibit a suitable divisor and an increasing-root decomposition. For the universal problem, one can exhibit a decomposition for every divisor in $P(n)$. Since there are at most $n$ such divisors and each decomposition has a polynomial-size representation, the combined certificate is still polynomial. Thus the universal quantifier does not prevent membership in \NP. We give the formal argument in Section~\ref{subsection:prime-square-reduction}. 

We now discuss how to establish the hardness part of Theorem~\ref{theorem:existential-universal-hardness}. 
Theorem~\ref{theorem:w1-hardness-general} proves \NP-hardness when $k$ is prescribed, but it does not imply Theorem~\ref{theorem:existential-universal-hardness}. An instance encoding a particular $k$ might admit an increasing root for another nontrivial divisor. To avoid this difficulty, we construct permutations of length $p^2$, where $p$ is prime. Since $P(p^2)=\{p\}$, the existential and universal conditions coincide on these instances. Both questions therefore reduce to a single prescribed-root problem.

\begin{theorem}
\label{theorem:prime-square-hardness}
It is \NP-complete to decide, given a permutation $\pi\in\SymGroup(p^2)$ with $p$ prime, whether $\pi$ admits an increasing $p$-root.
\end{theorem}

Theorem~\ref{theorem:prime-square-hardness} is the main ingredient in the proof of Theorem~\ref{theorem:existential-universal-hardness}. Its construction is closely related to the reduction of Theorem~\ref{theorem:w1-hardness-general}. In fact, both are instances of the bin packing gadget of Lemma~\ref{lemma:bin-packing-gadget}. The earlier reduction preserves the number of bins as the number of increasing subsequences; here we increase that number to a prime equal to the common subsequence length.

\subsection{\NP-completeness via prime-square permutations}
\label{subsection:prime-square-reduction}

As in Section~\ref{section:increasing-k-root}, we reduce from
the exact-fill variant of \textsc{Unary Bin Packing}.
Recall that an instance $I=(a_1,\ldots,a_r;B;k)$ consists
of $r$ items with positive integer sizes $a_j\leq B$,
a bin capacity $B$, and $k$ bins, with
$\sum_{j=1}^r a_j=kB$. The question is whether the
items can be partitioned into $k$ groups, each of
total size exactly $B$. As established in
Section~\ref{section:increasing-k-root}, this variant
is strongly \NP-complete, since it remains \NP-complete
when the numerical values are encoded in unary
(see~\cite{GareyJohnson1979}).
Unary encoding ensures that the permutation constructed
below has polynomial length.

The bin packing gadget of
Lemma~\ref{lemma:bin-packing-gadget} produces, for every
$t\geq k$, a permutation of length $t(B+r)$ that admits
an increasing $t$-root precisely when $I$ is feasible.
To obtain a prime-square length, we therefore want
to choose $t=B+r$ and ensure that this quantity is prime.
The following padding lemma establishes that this
additional restriction does not affect hardness.

\begin{lemma}
\label{lemma:prime-bin-packing}
The exact-fill variant of \textsc{Unary Bin Packing}
remains strongly \NP-complete when restricted to
instances for which $B+r$ is prime.
\end{lemma}

\begin{proof}
Consider an instance $I=(a_1,\ldots,a_r;B;k)$
of the exact-fill variant of \textsc{Unary Bin Packing} (without primeness condition a priori).
Since $a_j\leq B$ for every $j$, we have
$kB=\sum_{j=1}^r a_j\leq rB$, and hence $r\geq k$.
Put $X=B+r$.

Since $B\geq1$ and $r\geq1$, we have $X\geq2$.
By Bertrand's postulate (also known as Chebyshev's theorem), there exists a prime $p$
with $X<p<2X$. Put $h=p-X$.
Construct a new instance of the exact-fill variant of \textsc{Unary Bin Packing} by adding $h$ items of
size $B$ and $h$ bins, leaving the original items $a_1,\ldots,a_r$
and capacity $B$ unchanged. The new instance has
$r'=r+h$ items and $k'=k+h$ bins, and satisfies
$B+r'=p$. Moreover, its total item size is
$(k+h)B=k'B$, so it satisfies the exact-fill condition.

A feasible packing of the original instance extends
to the new one by placing each added item in a
separate bin. Conversely, every added item has size
$B$ and therefore occupies an entire bin in any
feasible packing. Removing these items and their
bins leaves a feasible packing of the original
instance. Thus the transformation preserves feasibility.

Since the input is encoded in unary, $X$ is bounded
by the input length. A prime between $X$ and $2X$
can be found in polynomial time by testing successive
integers, even using trial division for primality
testing. Furthermore, $h<X$, so the number of added
items and bins is polynomially bounded. The
transformation is therefore polynomial-time and
preserves unary encoding. The restricted problem
is \NP-hard, and membership in \NP\ is immediate.
Since hardness persists under unary encoding,
it is strongly \NP-complete.
\end{proof}

We now apply the previously seen gadget with the number of subsequences chosen equal to their common length. This is the only additional step needed beyond the reduction of Section~\ref{subsection:fixed-k}. 

\begin{proof}[of Theorem~\ref{theorem:prime-square-hardness}]
Membership in \NP\xspace is immediate: a certificate specifies a partition of the positions into $p$ sets of size $p$, and one checks in polynomial time that each induced subsequence is increasing.

For hardness, take an instance $I=(a_1,\ldots,a_r;B;k)$ of the exact-fill variant of \textsc{Unary Bin Packing} satisfying Lemma~\ref{lemma:prime-bin-packing}, and put $p=B+r$. As $kB=\sum_{j=1}^r a_j\leq rB$, we have $r\geq k$, and hence $p>k$. Applying Lemma~\ref{lemma:bin-packing-gadget} with $t=p$ gives a permutation $\pi_p(I)$ of length $p(B+r)=p^2$ that admits an increasing $p$-root if and only if $I$ is feasible.

The construction is polynomial-time. Indeed, the source instance is encoded in unary, so $p=B+r$ is bounded by its input length, and the permutation of length $p^2$ can be explicitly constructed in polynomial time. This establishes \NP-hardness, and concludes the proof.
\end{proof}

The reduction also explains the relationship between the two hardness results. Theorem~\ref{theorem:w1-hardness-general} uses the bin packing gadget with $t=k$, preserving the number of bins and hence the parameter. Theorem~\ref{theorem:prime-square-hardness} instead uses $t=B+r=p$, so the number of subsequences and their common length coincide. The additional increasing block is attached by a skew sum, ensuring that no increasing subsequence can meet both the original gadget and the padding block. A direct sum would not provide this separation.

In particular, the prime-square instances lie at the balance point $k=m=\sqrt n$ of the two parameters considered in Section~\ref{section:increasing-k-root}. The general $n^{O(k)}$ algorithm does not yield polynomial time in this regime, while Theorem~\ref{thm:321-subexponential} gives a subexponential algorithm on $\Av(321)$ without settling its polynomial-time complexity. The prime-square construction demonstrates hardness at this balance point for unrestricted permutations.

We can now complete the proof of the main theorem of this section.

\begin{proof}[of Theorem~\ref{theorem:existential-universal-hardness}]
For the existential problem, membership in \NP\xspace follows by providing a divisor $k\in P(n)$ and a partition of the positions of $\pi$ into $k$ increasing subsequences of size $n/k$. Both the divisor condition and the decomposition can be checked in polynomial time.

For the universal problem, a certificate consists of an increasing $k$-root for every $k\in P(n)$. There are at most $n$ such divisors, and each root can be encoded by assigning the label of an increasing subsequence to every position. The certificate therefore has polynomial size and can be verified in polynomial time. If $P(n)$ is empty, the universal condition holds vacuously.

For hardness, consider the permutations of length $p^2$ constructed in the proof of Theorem~\ref{theorem:prime-square-hardness}. Since $p$ is prime, the only nontrivial proper divisor of $p^2$ is $p$. Thus both the existential and universal conditions are equivalent to the existence of an increasing $p$-root. Theorem~\ref{theorem:prime-square-hardness} establishes \NP-hardness for both problems, completing their \NP-completeness proofs.

Finally, deciding whether a permutation admits no increasing $k$-root for any $k\in P(n)$ is the complement of the existential problem and is therefore \coNP-complete.
\end{proof}

Theorem~\ref{theorem:existential-universal-hardness} settles the complexity of the quantified problems on unrestricted permutations. The construction has two noteworthy limitations. First, when the padding block in Lemma~\ref{lemma:bin-packing-gadget} is nonempty, the resulting permutation contains both $231$ and $312$, so the reduction does not establish hardness within either avoidance class. Second, the proof uses lengths with a single nontrivial proper divisor and therefore does not reveal how root conditions for different divisors interact.

These questions lead naturally to Section~\ref{section:simultaneous-roots}, where refinement relates increasing roots associated with comparable divisors. That section also shows that the arithmetic structure of the length matters: the quantified problems are \NP-complete on lengths $p^2$ with variable prime $p$, whereas they are polynomial-time solvable on lengths that are powers of $2$. Both families have linearly ordered divisor lattices, so the distinction cannot be explained by their order structure alone. The size of the prime divisor, and hence the range of admissible subsequence lengths, is essential.

%%%%%%%%%%%%%%%%%%%%%%%%%%%%%%%%%%%%%%%%%%%%%%%%%%%%%%%%%%%%%%
% Simultaneous root conditions and divisor arithmetic
%%%%%%%%%%%%%%%%%%%%%%%%%%%%%%%%%%%%%%%%%%%%%%%%%%%%%%%%%%%%%%

\section{Simultaneous root conditions and divisor arithmetic}
\label{section:simultaneous-roots}

Section~\ref{section:hardness} established the complexity of deciding whether a permutation admits an increasing root for at least one, or for every, nontrivial proper divisor of its length. We now investigate how these root conditions are related. The simple yet central observation is that increasing-root decompositions can be refined: increasing the number of subsequences along the divisibility order preserves feasibility.

This elementary property has two consequences. First, it reduces the quantified problems to root conditions associated with extremal divisors. Second, it imposes restrictions on the sets of admissible numbers of subsequences. We examine whether these restrictions are sufficient, then use the extremal-divisor criterion to derive algorithms for lengths with restricted prime factors.

\subsection{Refinement and extremal divisors}
\label{subsection:refinement}

\editG{Recall that} for a positive integer $n$, $P(n)=\{k:k\mid n,\ 1<k<n\}$ is the set of nontrivial proper divisors of $n$. We now equip this set with the structure of a partially ordered set, ordering it with the divisibility order (which actually gives to this poset a lattice structure). For $\pi\in\SymGroup(n)$, define
\[
E^\ast(\pi)=\{k\in P(n):\pi\text{ admits an increasing }k\text{-root}\}.
\]
Thus $E^\ast(\pi)$ records exactly the nontrivial root conditions satisfied by $\pi$. The trivial divisors are excluded: an increasing $n$-root always exists, while an increasing $1$-root exists only for the increasing permutation.

\begin{lemma}[Refinement of increasing roots]
\label{lemma:refinement-identity-root}
Let $\pi\in\SymGroup(n)$, and let $k,\ell$ be divisors of $n$ with $k\mid\ell$. If $\pi$ admits an increasing $k$-root, then it admits an increasing $\ell$-root. Consequently, $E^\ast(\pi)$ is upward closed in $P(n)$ under divisibility.
\end{lemma}

\begin{proof}
\editM{Suppose that $\pi$ is partitioned into $k$ increasing subsequences $L_1, \dots, L_k$, each of length $n/k$. Write $\ell=tk$. Then each subsequence has length $t(n/\ell)$. Split each subsequence $L_i$ into $t$ shorter subsequences of length $n/\ell$ (which is indeed an integer since $\ell$ divides $n$); this can be done in any possible way, for instance by processing entries of $L_i$ from left to right, and creating a new short subsequence as soon as $n/\ell$ entries have been read. Every such short subsequence is increasing, the total number of such short subsequences is $\ell$, and the resulting $\ell$ subsequences partition $\pi$. Thus $\pi$ admits an increasing $\ell$-root.}
\end{proof}

Refinement propagates feasibility from a divisor to its multiples, but not necessarily to numerically larger divisors. In particular, it imposes no implication between incomparable elements of $P(n)$.

For composite $n$, the minimal elements of $P(n)$ are the distinct prime divisors of $n$, and its maximal elements are the divisors $n/p$, where $p$ ranges over those primes. The refinement lemma therefore reduces the two quantified problems to opposite ends of the divisor lattice.

\begin{proposition}[Extremal-divisor criterion]
\label{prop:extremal-divisors}
Let $\pi\in\SymGroup(n)$, where $n$ is composite.
\begin{enumerate}
\item The permutation $\pi$ admits an increasing $k$-root for every $k\in P(n)$ if and only if it admits an increasing $p$-root for every prime divisor $p$ of $n$.
\item The permutation $\pi$ admits an increasing $k$-root for at least one $k\in P(n)$ if and only if it admits an increasing $(n/p)$-root for at least one prime divisor $p$ of $n$.
\end{enumerate}
\end{proposition}

\begin{proof}
For the first assertion, necessity is immediate. Conversely, let $k\in P(n)$ and choose a prime divisor~$p$ of $k$. By assumption, $\pi$ admits an increasing $p$-root. Since $p\mid k$, Lemma~\ref{lemma:refinement-identity-root} gives an increasing $k$-root.

For the second assertion, suppose that $\pi$ admits an increasing $k$-root for some $k\in P(n)$. Since $n/k>1$, choose a prime divisor $p$ of $n/k$. Then $k\mid n/p$, so refinement gives an increasing $(n/p)$-root. The converse is immediate because $n/p\in P(n)$.
\end{proof}

The two assertions in Proposition~\ref{prop:extremal-divisors} are dual in the divisor lattice: universal feasibility is governed by its minimal elements, whereas existential feasibility is governed by its maximal elements. This duality also separates the two algorithmic parameters studied in Section~\ref{section:increasing-k-root}. For the universal problem, the remaining tests prescribe a prime \emph{number of subsequences}. For the existential problem, they prescribe a prime \emph{subsequence length}, since an increasing $(n/p)$-root consists of subsequences of length $p$.

This distinction matters computationally. Proposition~\ref{prop:dp-id-root} gives an $n^{O(k)}$ algorithm when the number of subsequences is $k$, while Proposition~\ref{prop:fixed-factor-length-hardness} establishes hardness for fixed subsequence lengths covered by its statement. Thus the stronger universal condition is controlled by the parameter for which we have a general \XP\  algorithm, whereas the weaker existential condition is controlled by a parameter for which hardness persists even at fixed values.

The universal problem consequently admits a useful algorithmic bound in terms of the prime factors of the permutation length. Write $P^+(n)$ for the largest prime divisor of $n$, when $n\geq2$.

\begin{corollary}
\label{cor:universal-smooth}
The universal increasing-root problem is solvable in time $n^{O(P^+(n))}$ for composite lengths~$n$. In particular, it belongs to $\XP$ when parameterized by $P^+(n)$ and is polynomial-time solvable on lengths whose prime factors are bounded by a fixed constant.
\end{corollary}

\begin{proof}
By Proposition~\ref{prop:extremal-divisors}(1), it suffices to test whether $\pi$ admits an increasing $p$-root for each distinct prime divisor $p$ of $n$. There are at most $\log_2 n$ such primes. Each test takes time $n^{O(p)}$, and hence at most $n^{O(P^+(n))}$, by Proposition~\ref{prop:dp-id-root}. The prime divisors can be found in polynomial time by trial division. %The cases $n=1$ and prime $n$ are immediate.\todo{MB: enlever la derniere phrase, non ?}
\end{proof}

Theorem~\ref{theorem:prime-square-hardness} shows
that the universal problem is already \NP-complete
on lengths $p^2$ when $p$ varies among the primes. This does not
settle its parameterized complexity with respect
to $P^+(n)$. Indeed, on lengths $p^2$,
parameter $p$ bounds the entire permutation length,
so the restricted problem is automatically
fixed-parameter tractable: enumerating assignments
of the $p^2$ entries to $p$ labeled classes takes
$p^{(p^2)}\cdot\operatorname{poly}(p)$ time.
This raises the following question: 
%\begin{question}
%\label{question:universal-w1}
Is the universal increasing-root problem
fixed-parameter tractable when parameterized
by the largest prime factor $P^+(n)$?
%\end{question}
%\todo{GF: je trouve bizarre la manière dont on présente les Questions 5.5 et 5.6. On ne fait ça qu'ici. Suggestion: juste poser les questions dans le texte (pour celle-ci, dans le paragraphe qui précède). MB : Fait}

For the existential problem, Proposition~\ref{prop:extremal-divisors}(2) gives a different description: it is the disjunction, over the prime divisors $p$ of $n$, of the conditions that $\pi$ can be partitioned into increasing subsequences of length $p$. 
\editM{As we have seen when proving Proposition~\ref{prop:m=2},} 
the case $p=2$ reduces to perfect matching in the complement of the permutation graph. For the larger fixed prime lengths covered by Proposition~\ref{prop:fixed-factor-length-hardness}, the corresponding prescribed-length problem is \NP-complete on unrestricted permutations. This hardness does not, by itself, establish hardness of the existential problem on lengths with restricted prime factors, since other prime divisors may provide alternative roots.

\subsection{Incomparable divisors and realizable root profiles}
\label{subsection:comparable-incomparable}

\editG{Lemma~\ref{lemma:refinement-identity-root}} %The refinement lemma
gives a necessary condition on $E^\ast(\pi)$: it must be upward closed. It is less clear whether the permutation structure imposes further restrictions. In particular, root conditions associated with incomparable divisors concern decompositions of the same permutation and need not be independent.

The smallest length whose nontrivial proper divisors include both comparable and incomparable elements is $n=12$. Here $P(12)=\{2,3,4,6\}$, with covering relations $2\mid4$, $2\mid6$, and $3\mid6$. This poset has exactly eight upward-closed subsets \editM{(including the empty set and the full set)}.

Table~\ref{tab:identity-root-distribution-n12}
records the root profiles of all $12!$
permutations of length $n=12$. For each
permutation, we tested \editM{the existence of an increasing $k$-root for} 
the four nontrivial
proper divisors $k\in\{2,3,4,6\}$ using
the dynamic programming algorithm of
Proposition~\ref{prop:dp-id-root}. 
The resulting four Boolean values determine
one of the eight profiles permitted by
Lemma~\ref{lemma:refinement-identity-root}.
The table gives the number of permutations
realizing each profile. The counts sum to
$12!=479\,001\,600$, and every observed
profile satisfies the divisibility
implications established by refinement\editM{, as expected}.

\begin{table}[htbp]
\centering
\small
\begin{tabular}{ccccrr}
\toprule
\multicolumn{4}{c}{\(k\)} &
\multirow{2}{*}{Total} &
\multirow{2}{*}{Proportion}\\
\(2\)&\(3\)&\(4\)&\(6\)&&\\
\midrule
0&0&0&0&106\,383\,764&0.222095\\
0&0&0&1&257\,872\,761&0.538355\\
0&0&1&0&131\,068&0.000274\\
0&0&1&1&99\,651\,776&0.208041\\
0&1&0&1&73\,499&0.000153\\
0&1&1&1&14\,755\,488&0.030805\\
1&0&1&1&378&0.000001\\
1&1&1&1&132\,866&0.000277\\
\midrule
\multicolumn{4}{r}{Total (\(12!\))}&479\,001\,600&\\
\bottomrule
\end{tabular}
\caption{Distribution of the $12!$ permutations of length $n=12$ according to the nontrivial proper divisors $k\in\{2,3,4,6\}$ for which an increasing $k$-root exists. A $1$ indicates that the corresponding root exists. Proportions are rounded to six decimal places.}
\label{tab:identity-root-distribution-n12}
\end{table}

\editM{Generally, several questions may be asked on the root profiles that can appear. We record a few such questions here: 
For which positive integers $n$ does every upward-closed subset of $P(n)$ correspond to~$E^\ast(\pi)$ for some $\pi\in\SymGroup(n)$? Otherwise, can the realizable increasing-root profiles be characterized in terms of the divisor lattice of $n$? Can the structure of permutations realizing certain root profiles be characterized? }

\editM{The data collected for length $n=12$ can be confronted with these questions.} 
\editM{Observe first that} all eight upward-closed subsets of $P(12)$ occur\editM{, which was not guaranteed a priori}. This indicates that, at length~$n=12$, refinement imposes all the restrictions on possible root profiles: there are no additional implications between the four root conditions. The profiles $(0,0,1,0)$ and $(0,0,0,1)$ show, in particular, that the conditions for $4$ and $6$ subsequences are independent, while $(0,1,0,1)$ shows that a $3$-root need not imply a $4$-root.

Incomparability already has a simple manifestation at length $6$. The permutation $345162$ admits an increasing $3$-root but no increasing $2$-root, as discussed in the introduction. Conversely, $456123=\INCREASING_3\ominus\INCREASING_3$ admits an increasing $2$-root but no increasing $3$-root. The latter permutation is the unique permutation of length $6$ with this profile. The analogous phenomenon occurs at length $10$: the unique permutation admitting an increasing $2$-root but no increasing $5$-root is $\INCREASING_5\ominus\INCREASING_5$.
These observations suggest that the family $\INCREASING_p\ominus\INCREASING_p$ may have a special role. 
%More generally, the exhaustive results\todo{GF: pas clair: $n=12$ ou plus large?} motivate the following question.

%\begin{question}
%\label{question:realizable-root-profiles}
%For which positive integers $n$ does every upward-closed subset of $P(n)$ occur as\todo{GF: "corresponds to" plutôt que "occurs as"?} $E^\ast(\pi)$ for some $\pi\in\SymGroup(n)$? Can the realizable\todo{terme OK ici pour MB. Idem GF.} increasing-root profiles be characterized in terms of the divisor lattice of $n$?
%\end{question}
%\todo{GF: même remarque que pour la Question 5.5}

The empty and full profiles are always realizable: the decreasing permutation has no nontrivial increasing root, while the increasing permutation admits every such root. The question therefore concerns the intermediate upward-closed subsets. The computation at length $n=12$ shows that refinement is sufficient in one nontrivial case, but a general answer will require structural constructions rather than exhaustive enumeration alone.

%\todo[inline]{MB : je préfèrerais qu'on enlève le paragraphe ci-dessous. Ou, sinon, qu'on l'écrive sur l'ensemble des permutations de taille $n=12$, pas que sur celles qui évitent $321$. GF: d'accord, mais je veux bien en rediscuter (pour que je comprenne mieux l'arrivée du Av(321) dans l'argumentaire)...}
%The numerical data also provide an enumerative perspective. Among the $208,012$ permutations of length $n=12$ avoiding $321$, exactly $133,244$ admit an increasing $2$-root, approximately $64.1\%$. This illustrates that the existence of a bipartition into increasing subsequences does not guarantee that the two subsequences can be chosen with equal sizes. Understanding the asymptotic proportion of such permutations is a natural companion to the structural realizability question.

\subsection{Prime-power lengths}
\label{subsection:prime-power-lengths}

Prime-power lengths provide a particularly transparent application of the extremal-divisor criterion. Let $n=p^m$, where $p$ is prime and $m\geq2$. The nontrivial proper divisors are $p,p^2,\ldots,p^{m-1}$, forming a chain under divisibility. Every upward-closed subset of this chain is therefore either empty or a terminal segment. %\todo{GF: mieux expliciter "terminal segment" ou laisser comme ça?}
The existential and universal conditions reduce to opposite ends of the chain.

\begin{proposition}[Prime-power collapse]
\label{prop:prime-power-collapse}
Let $n=p^m$, where $p$ is prime and $m\geq2$, and let $\pi\in\SymGroup(n)$.
\begin{enumerate}
\item The permutation $\pi$ admits an increasing $k$-root for every nontrivial proper divisor $k$ of $n$ if and only if it admits an increasing $p$-root.
\item The permutation $\pi$ admits an increasing $k$-root for at least one nontrivial proper divisor $k$ of $n$ if and only if it admits an increasing $p^{m-1}$-root.
\end{enumerate}
\end{proposition}

\begin{proof}
Every nontrivial proper divisor of $p^m$ is a multiple of $p$ and divides $p^{m-1}$. Both assertions therefore directly follow from Lemma~\ref{lemma:refinement-identity-root}.
\end{proof}

The two \editG{above} assertions expose the different parameters governing the quantified problems. The universal condition reduces to an increasing $p$-root, with a prescribed number of subsequences. The existential condition reduces to an increasing $p^{m-1}$-root, that is, a partition into increasing subsequences of prescribed length~$p$.

For the universal problem, Corollary~\ref{cor:universal-smooth} gives an $n^{O(p)}$ algorithm. In particular, when $p$ is fixed, the running time is polynomial independently of the exponent $m$.

\begin{corollary}
\label{cor:fixed-prime-universal}
For every fixed prime $p$, the universal increasing-root problem is polynomial-time solvable on permutations whose lengths are powers of $p$.
\end{corollary}

%\begin{proof}
%For lengths $p^m$ with $m\geq2$, Proposition~\ref{prop:prime-power-collapse} reduces the universal condition to the existence of an increasing $p$-root. Since $p$ is fixed, Proposition~\ref{prop:dp-id-root} decides this condition in polynomial time. The cases $m=0$ and $m=1$ are immediate from the definition.
%\end{proof}

%\todo{GF: pour moi le Corollaire ci-dessus et sa preuve, c'est un cas particulier du Corollaire~\ref{cor:universal-smooth} (qui dit que le pb est dans XP). A mon avis invoquer Prop 5.4 et Prop 3.1 est plus compliqué (même si ça reste correct).}

Specializing Corollary~\ref{cor:fixed-prime-universal} to $p=2$ gives a polynomial-time solution for the universal problem in the particular case permutations whose length are powers of two. But there is more: in this case, also the existential problem has an especially simple solution. Indeed, on input permutations of length $n=2^m$ the maximal relevant divisor is $2^{m-1}$, so the required decomposition consists of increasing pairs. Such a decomposition is exactly a perfect matching in the complement of the permutation graph (see again the proof of Proposition~\ref{prop:m=2}): two positions can form a pair precisely when their entries are in increasing order.
Combining this matching formulation with the algorithm for increasing $2$-roots (see Corollary~\ref{cor:increasing-2-root-algorithm}) gives polynomial-time solvability for both quantified problems on powers of two.

\begin{corollary}
\label{cor:powers-of-two-universal}
On permutations of length $2^m$, with $m\geq2$, both the existential and universal increasing-root problems are polynomial-time solvable.
\end{corollary}

\begin{comment}
\begin{proof}
By Proposition~\ref{prop:prime-power-collapse}, the universal problem reduces to deciding whether the permutation admits an increasing $2$-root. This can be done in polynomial time by Corollary~\ref{cor:increasing-2-root-algorithm}.

The existential problem reduces to deciding whether the permutation admits an increasing $2^{m-1}$-root, equivalently a partition into increasing pairs. Construct the complement of the permutation graph, joining two positions when they form an increasing pair. The required partition exists if and only if this graph has a perfect matching, which can be tested in polynomial time, as discussed for Proposition~\ref{prop:m=2}.
\end{proof}
\end{comment}

The contrast between powers of two and general prime powers is not explained by the shape of their divisor lattices: these lattices are chains in both cases. What matters is the computational difficulty of the root conditions at their extremal elements. At the lower end, the universal condition prescribes $p$ subsequences, giving polynomial time for fixed $p$ but \NP-completeness when $p$ varies, already on lengths~$n=p^2$. At the upper end, the existential condition prescribes subsequence length $p$, giving a matching problem for $p=2$ but a substantially different recognition problem for larger primes, as shown for instance by Proposition~\ref{prop:fixed-factor-length-hardness}.
%\todo{GF: peut-on préciser le "substantially different" en terme de complexité?}
% on peut faire référence à \ref{prop:fixed-factor-length-hardness}, 

%These results bring together the three main themes of the paper. Divisibility determines which root conditions imply others; refinement reduces the quantified questions to extremal divisors; and the algorithms and hardness results for prescribed roots determine the cost of testing those extremal conditions. The arithmetic simplification can be decisive, as for powers of two, but it need not make the problem easy. Indeed, on prime-square lengths the divisor lattice has only one nontrivial proper element, yet the existential and universal problems remain \NP-complete.\todo{GF: j'ai du mal à comprendre ces 2 dernières phrases: "arithmetic simplification", "need not make", "proper element"}
%\todo[inline]{GF: pour résumer sur cette Section 5, je pense que (a) il faut poser les Questions 5.5 et 5.6 dans le texte et (b) il faut raccourcir le 5.3.}

%%%%%%%%%%%%%%%%%%%%%%%%%%%%%%%%%%%%%%%%%%%%%%%%%%%%%%
% Section: Concluding remarks
%%%%%%%%%%%%%%%%%%%%%%%%%%%%%%%%%%%%%%%%%%%%%%%%%%%%%%

\section{Concluding remarks}
\label{section:concluding-remarks}

We have investigated partitions of permutations into increasing subsequences of equal length, considering both a prescribed number of subsequences and the existence of increasing roots for different divisors of the permutation length. The results reveal a substantial asymmetry between the number of subsequences and their common length, as well as a strong dependence on the structure of the permutation. For a prescribed number $k$ of subsequences, the general problem belongs to $\XP$ but is $\W[1]$-hard when parameterized by~$k$, while fixing the subsequence length does not in general make recognition tractable. Pattern avoidance leads to a finer complexity landscape: recognition remains $\NP$-complete on $\Av(231)$ and $\Av(312)$, is polynomial-time solvable on $\Av(132)$, $\Av(213)$, and $\Av(123)$, and admits a subexponential algorithm on $\Av(321)$. For the existential and universal problems, we establish $\NP$-completeness despite the strong dependencies imposed by refinement among root conditions associated with different divisors. These results illustrate how the balance requirement can fundamentally change the complexity of decompositions that would otherwise be easy to recognize.

The most immediate unresolved complexity question concerns $\Av(321)$. The algorithm of Theorem~\ref{thm:321-subexponential} runs in time $n^{O(\min\{k,m\})}$, where $m=n/k$, and hence in subexponential time when both parameters vary. Whether this can be improved to polynomial time, or whether recognition is $\NP$-complete on this class, remains open. Equivalently, the question concerns equitable proper coloring of bipartite permutation graphs. Our algorithm relies on the existence of an equitable coloring with at most $\min\{k,m-1\}$ mixed color classes. Since this bound follows from a general property of bipartite graphs, it does not exploit the additional structure of bipartite permutation graphs.%\todo{GF: il me semble que cette phrase fait écho à la boîte de MB juste avant le Corollaire 3.13} 
A sharper structural description of mixed classes, or an algorithm that avoids enumerating them explicitly, could therefore lead to further progress.

The two parameters lead to distinct complexity questions for the general recognition problem. When the number $k$ of subsequences is prescribed, the $n^{O(k)}$ dynamic program gives polynomial-time solvability for every fixed $k$, while $\W[1]$-hardness rules out fixed-parameter tractability unless $\FPT=\W[1]$. Whether the problem belongs to $\W[1]$ remains open. Prescribing the common subsequence length $m$ yields a different picture: recognition is polynomial-time solvable for $m=2$ but $\NP$-complete for every fixed $m\geq6$, leaving the cases $m\in\{3,4,5\}$ unresolved. Among these, $m=3$ and $m=5$ are particularly relevant to existential increasing-root recognition, since existential feasibility reduces to testing prime subsequence lengths, by the extremal-divisor criterion. 
% Since the case $m=2$ is already polynomial-time solvable, polynomial-time algorithms for $m=3$ and $m=5$ would imply polynomial-time existential recognition for every permutation whose length is $5$-smooth.

The interaction between pattern avoidance and quantified root conditions is another natural direction. On $\Av(132)$, $\Av(213)$, and $\Av(123)$, the existential and universal problems are polynomial-time solvable because prescribed increasing roots can be recognized in polynomial time and there are only polynomially many divisors to consider. By contrast, the $\NP$-completeness of prescribed recognition on $\Av(231)$ and $\Av(312)$ does not immediately determine the complexity of the quantified problems on these classes. A reduction must control not only the intended number of subsequences but also the possibility of increasing roots corresponding to other divisors, as illustrated by our prime-square construction. Beyond computational complexity, refinement raises a structural question about the possible sets of admissible root exponents. The set $E^\ast(\pi)$ is upward closed under divisibility, and exhaustive enumeration at length~$n=12$ shows that every upward-closed subset of the corresponding divisor poset is realizable. Determining whether this holds at arbitrary lengths, or identifying additional constraints when it fails, could reveal relations between increasing decompositions that are not explained by refinement alone.

A further direction concerns uniqueness and multiplicity, which are not addressed by the recognition problems studied here. When a permutation admits an increasing $k$-root, the common pattern is necessarily $\INCREASING_{n/k}$, but this does not imply that $\INCREASING_{n/k}$ is the only $k$-th shuffle root of the permutation: other patterns of the same length may also yield valid decompositions. It is therefore natural to investigate when the increasing pattern is the unique $k$-th shuffle root, among all possible patterns. Even when the root pattern is fixed, its realizations need not be unique. One may ask for the number of partitions of the entries into~$k$ increasing subsequences of length $n/k$ (partitions that differ only by a permutation of their parts being considered identical). This multiplicity corresponds to the number of equitable proper colorings of the permutation graph with unlabeled color classes, and naturally leads to counting and uniqueness questions alongside the decision problems considered in this paper. In particular, it would be interesting to determine whether the structural restrictions that make recognition tractable also permit efficient counting, or\editG{, to the contrary,} whether counting remains difficult even on classes admitting polynomial-time recognition algorithms.

More broadly, increasing roots form a particularly structured instance of permutation unshuffling, since the prescribed common subsequence is determined by its length. The present results separate the difficulty of balancing the subsequences from that of choosing their common pattern. Extending this perspective to other prescribed patterns, to families of admissible roots, or to questions of uniqueness and multiplicity may help clarify how these two sources of combinatorial complexity interact.

\section*{Acknowledgments}
We are grateful to the Leibniz Center for Informatics in Schloss Dagstuhl for hosting a joint research week of the three authors \editG{(Research Meeting 22209)}, which prompted the work reported in this paper. 

%%%%%%%%%%%%%%%%%%%%%%%%%%%%%%%%%%%%%%%%%%%%%%%%%%%%%%
% References
%%%%%%%%%%%%%%%%%%%%%%%%%%%%%%%%%%%%%%%%%%%%%%%%%%%%%%

% \paragraph*{Acknowledgements.}
% I want to thank \dots

\bibliography{references}

%%%%%%%%%%%%%%%%%%%%%%%%%%%%%%%%%%%%%%%%%%%%%%%%%%%%%%

\end{document}